\documentclass[11pt]{article}

\usepackage[hmargin=0.85in,vmargin=0.9in]{geometry}
\usepackage{amsmath,amssymb,amsfonts,amsthm,mathtools,bm}
\usepackage{aliascnt}
\usepackage{graphicx,xcolor}
\graphicspath{{figures/}}
\usepackage{placeins}
\usepackage{enumitem}
\usepackage[sort&compress,numbers]{natbib}
\usepackage[colorlinks=true,linkcolor=blue,citecolor=blue,urlcolor=blue]{hyperref}
\hypersetup{
  pdftitle={Error estimate of an explicit symmetric exponential wave integrator for the generalized KdV equation},
  pdfauthor={Junqing Jia and Chushan Wang},
  pdfkeywords={generalized Korteweg--de Vries equation, symmetric exponential wave integrator, Fourier spectral method, error estimate}
}
\usepackage{bookmark}
\usepackage{microtype}
\usepackage[capitalize,nameinlink,noabbrev]{cleveref}
\usepackage{booktabs}
\crefname{equation}{}{}

\allowdisplaybreaks
\numberwithin{equation}{section}
\setlist[itemize]{leftmargin=2em}
\setlist[enumerate]{leftmargin=2em}

\theoremstyle{plain}
\newtheorem{theorem}{Theorem}[section]
\newaliascnt{proposition}{theorem}
\newtheorem{proposition}[proposition]{Proposition}
\aliascntresetthe{proposition}
\newaliascnt{lemma}{theorem}
\newtheorem{lemma}[lemma]{Lemma}
\aliascntresetthe{lemma}
\newaliascnt{corollary}{theorem}
\newtheorem{corollary}[corollary]{Corollary}
\aliascntresetthe{corollary}
\theoremstyle{definition}
\newaliascnt{assumption}{theorem}

\aliascntresetthe{assumption}
\theoremstyle{remark}
\newaliascnt{remark}{theorem}

\aliascntresetthe{remark}

\crefname{theorem}{Theorem}{Theorems}
\Crefname{theorem}{Theorem}{Theorems}
\crefname{proposition}{Proposition}{Propositions}
\Crefname{proposition}{Proposition}{Propositions}
\crefname{lemma}{Lemma}{Lemmas}
\Crefname{lemma}{Lemma}{Lemmas}
\crefname{corollary}{Corollary}{Corollaries}
\Crefname{corollary}{Corollary}{Corollaries}
\crefname{assumption}{Assumption}{Assumptions}
\Crefname{assumption}{Assumption}{Assumptions}
\crefname{remark}{Remark}{Remarks}
\Crefname{remark}{Remark}{Remarks}

\newcommand{\R}{\mathbb{R}}
\newcommand{\Z}{\mathbb{Z}}

\newcommand{\ii}{\mathrm{i}}
\newcommand{\e}{\mathrm{e}}
\newcommand{\dd}{\mathrm{d}}
\newcommand{\rmd}{\mathrm{d}}
\newcommand{\per}{\mathrm{per}}

\newcommand{\T}{\mathcal{T}}

\NewDocumentCommand{\norm}{ o m }{\left\|#2\right\|\IfNoValueF{#1}{_{#1}}}

\newcommand{\Real}{\operatorname{Re}}
\DeclareMathOperator{\sinc}{sinc}
\DeclareMathOperator{\Op}{Op}

\newcommand{\cE}{\mathcal E}

\title{Error estimate of an explicit symmetric exponential wave integrator for the generalized KdV equation}
\author{Junqing Jia \and Chushan Wang}
\date{}

\begin{document}
\maketitle

\begingroup
\renewcommand{\thefootnote}{}
\hypersetup{urlcolor=black}
\footnotetext[0]{%
  \raggedright
  \setlength{\parindent}{1.8em}%
  \textsc{School of Mathematics, Shandong University, Jinan 250100, China}\par
  \textsc{Department of Statistics and CCAM, University~of~Chicago, Chicago, IL~60637}\par
  \textit{E-mail addresses}:
  \href{mailto:junqing.jia_mat@sdu.edu.cn}{\nolinkurl{junqing.jia_mat@sdu.edu.cn}},
  \href{mailto:chushanwang@uchicago.edu}{\nolinkurl{chushanwang@uchicago.edu}}.%
}
\endgroup

\begin{abstract}
We analyze a symmetric exponential wave integrator (sEWI)
for the generalized Korteweg--de Vries (gKdV) equation. The sEWI is an explicit two-step method obtained by applying an explicit exponential mid-point rule to the Duhamel formula. Under $H^7$-regularity of the solution, we establish second-order temporal convergence in the $L^2$-norm for the time semidiscretization and an $L^2$-error bound of order $O(\tau^2+h^7)$ for the full discretization by the Fourier spectral method, where $\tau$ is the time step size and $h$ is the mesh size. The fully discrete error estimate holds without any coupling condition between $\tau$ and $h$, and the spatial convergence order is optimal with respect to the regularity of the solution. A key ingredient in the proof is a nonlinear energy estimate for the filtered derivative nonlinearity, which relies crucially on the symmetry of the exponential quadrature rule. Combined with a modified energy argument, this estimate yields the stability needed to establish convergence of the sEWI. To obtain optimal spatial convergence, we introduce a smooth Fourier cutoff of the exact solution to avoid the loss of one order in the spatial error estimate due to the derivative nonlinearity. We further demonstrate the applicability of our analysis by extending it to the Crank--Nicolson leapfrog scheme. Numerical experiments confirm the convergence results and illustrate favorable long-time behavior.
\end{abstract}



\section{Introduction}
\label{sec1}

The Korteweg--de Vries (KdV) equation and the generalized KdV (gKdV) equation model weakly nonlinear, long-wavelength dispersive waves in shallow water, plasmas, and internal waves in stratified fluids~\cite{KortewegDeVries1895,WashimiTaniuti1966,Benjamin1966,KenigPonceVega1993}.
In this paper, we consider the following periodic gKdV equation
\begin{equation}\label{e1.1}
\left\{
\begin{aligned}
	&\partial_tu+\partial_x^3u+\frac{1}{p}\partial_x(u^p)=0,
        &&x\in\mathbb T=(-\pi,\pi),\quad t>0,\\
	&u(x,0)=u_0(x),&&x\in\mathbb T.
\end{aligned}
\right.
\end{equation}
Here $u=u(x,t)$ is real-valued, and
the integer $p\ge2$ is the power of the nonlinearity.
The cases $p=2$ and $p=3$ give the KdV and
modified KdV (mKdV) equations, respectively.

For the Cauchy problem of the periodic gKdV equations, local well-posedness
has been studied extensively~\cite{Bourgain1993,KenigPonceVega1996,Staffilani1997,CKSTT2003,CKSTT2004},
with the aim of lowering the regularity requirement on the initial data as
far as possible. In particular, the KdV equation ($p=2$) is globally well-posed in
$H^{-1}(\mathbb{T})$~\cite{KappelerTopalov2006,KillipVisan2019}, and the mKdV equation ($p=3$) is
globally well-posed in $H^{\frac{1}{2}}(\mathbb{T})$~\cite{CKSTT2003}. For higher powers ($p \geq 4$),
where integrability is lost, local results were
obtained~\cite{Staffilani1997,CKSTT2004}.

Numerical simulation has also played a central role in studying the gKdV equations,
which helps understand the formation and evolution of coherent wave patterns~\cite{ZabuskyKruskal1965,HollowayPelinovskyTalipova1999}.
A wide range of numerical methods has been proposed and analyzed for the gKdV
equations. These include finite difference methods~\cite{Goda1975,HoldenKoleyRisebro2015,CourtesLagoutiereRousset2020,DD2022}, time-splitting
methods~\cite{HoldenEtAl2011,HoldenLubichRisebro2013},
exponential integrators~\cite{CoxMatthews2002,KassamTrefethen2005,Klein2008},
resonance-based low-regularity integrators~\cite{HofmanovaSchratz2017,WuZhaoBIT2022,WuZhaoIMA2022,LiWuZhao2023,LiWeiZhao2026,MaierhoferSchratz2026,LiWu2026,AB}, spectral and pseudospectral
methods~\cite{FornbergWhitham1978,MadayQuarteroni1988,MaSun2001,Shen2003}, finite element
methods~\cite{BakerDougalisKarakashian1983,BonaEtAl1995}, and discontinuous
Galerkin methods~\cite{YanShu2002,BonaChenKarakashianXing2013}. The gKdV equations have a Hamiltonian structure, are time-reversible, and admit several conserved quantities, including the mass, momentum, and energy~\cite{Miura1968}. Thus, particular attention has been paid to designing structure-preserving numerical methods, which usually result in better long-time performance~\cite{HairerLubichWanner2006,MaierhoferSchratz2026,LiWeiZhao2026}.

In this work, we apply the symmetric exponential wave integrator (sEWI) to the gKdV equation \cref{e1.1}. The method is an explicit two-step discretization obtained by applying a centered exponential quadrature to
Duhamel's formula. It belongs to the classical exponential integration framework~\cite{HochbruckOstermann2010} and follows the sEWI construction for the nonlinear Schr\"odinger equation in~\cite{BaoWang2024}. Related midpoint and symmetric two-step methods have also been studied for Schr\"odinger and Dirac equations~\cite{Jahnke2018,FengXuYin2022,FengMaierhoferWang2025}. In terms of the error estimate, we rigorously establish the optimal second-order convergence in the $L^2$-norm for the sEWI at the time semidiscrete level assuming $H^{7}$-regularity of the solution. We further discretize the sEWI in space by the Fourier spectral method and establish, under the same $H^7$-regularity assumption, the $L^2$-error of order $O(\tau^2 + h^7)$ without any coupling condition between the time step size $\tau$ and the spatial mesh size $h$. In particular, the spatial convergence order is consistent with the regularity of the solution, which avoids the loss of one convergence order due to the derivative nonlinearity as in~\cite{MadayQuarteroni1988,DD2022}. The proposed proof seems to be generally applicable to a class of symmetric integrators. As an application, we extend it to a two-step symmetric finite difference scheme (also known as Crank--Nicolson leapfrog (CNLF) in the literature), and obtain an $L^2$-error of order $O(\tau^2 + h^9)$ under the $H^9$-regularity assumption without any coupling conditions between $\tau$ and $h$.

Compared with existing temporal discretizations, the sEWI offers several advantages. In contrast to standard explicit exponential Runge--Kutta and Lawson methods, the sEWI preserves time symmetry while retaining an explicit formulation, with a per-step computational cost comparable to that of exponential Euler.
Unlike time-splitting methods, it does not require a separate solver for the nonlinear subproblem. In contrast to resonance-based schemes, its construction does not depend on the specific interplay between the dispersive operator and the nonlinearity, making it readily applicable to various nonlinearities in the gKdV equation and to a broad class of nonlinear dispersive equations.

Interestingly, the sEWI also demonstrates a key analytical advantage when applied to the gKdV equations: the mid-point exponential quadrature provides the stabilization of the
derivative nonlinearity, which does not seem to be the case for standard non-symmetric exponential integrators.
In fact, Rousset and Schratz~\cite{RoussetSchratz2022} have already pointed out the
stability difficulties of the exponential Euler and first-order
Lawson integrators for KdV. To overcome this difficulty, they introduce additional filters (an effective
CFL condition) to these schemes and prove the convergence using discrete Bourgain spaces.
A different stabilization is used by Ostermann and Su~\cite{OstermannSu2020} for the first-order Lawson
integrator by introducing an artificial viscosity together with a weak CFL-type condition.
In comparison, we are able to establish the second-order convergence of the sEWI at the time-semidiscrete level, without introducing any additional stabilization or effective CFL conditions. The corresponding error bound for the Fourier spectral full discretization also holds without any condition coupling the time step and the mesh size.

In spite of these advantages, we admit that the sEWI certainly requires much stronger regularity to obtain the same convergence order as those resonance-based schemes. In fact, the regularity requirement is also stronger than that for the splitting methods and Lawson integrators due to the loss of the commutator structure in the local error. Hence, the sEWI is more suited to the long-time simulation of complicated interactions of smooth solutions such as the soliton dynamics.

In the following, we briefly explain this stabilization mechanism and the idea of our error estimate. For simplicity, we assume $p=2$, and the analysis remains essentially the same for $p \geq 3$.
The main stability issue of KdV is the derivative in the nonlinearity. Our starting point
is the integration-by-parts argument used to control the Burgers subflow in KdV splitting analysis~\cite{HoldenLubichRisebro2013}:
For real-valued $a$, the Leibniz rule and the skew-adjointness of
$\partial_x$ (or integration by parts) give
\begin{equation}\label{eq:burgers-energy}
 \begin{aligned}
 \Real\langle\partial_x(ah),h\rangle_{L^2}
 &=\langle a_xh,h\rangle_{L^2}
   +\Real\langle\partial_xh,ah\rangle_{L^2}\\
 &=\langle a_xh,h\rangle_{L^2}
   -\Real\langle h,\partial_x(ah)\rangle_{L^2}
 \end{aligned} \implies
 \Real\langle\partial_x(ah),h\rangle_{L^2}
 =\frac12\langle a_xh,h\rangle_{L^2}.
\end{equation}
This identity transfers the derivative from $h$ to $a$ in the energy estimate.
For the sEWI, the symmetric exponential quadrature replaces $\partial_x$
by $D_\tau=\Phi_\tau\partial_x$, where $\Phi_\tau$ is the Fourier multiplier
with symbol $\sinc(\tau k^3)$ (see \eqref{eq:Phi-def}).
Due to the symmetry of the sEWI, the symbol is real, so $\Phi_\tau$ is self-adjoint and $D_\tau$ is
skew-adjoint. With the Leibniz rule for the local differential operator
$\partial_x$ replaced by the exact commutator identity for the Fourier
multiplier $D_\tau$:
\begin{equation}\label{eq:commutator-leibniz}
 D_\tau(ah)=[D_\tau,a]h + aD_\tau h,\qquad
 [D_\tau,a]h:=D_\tau(ah)-aD_\tau h,
\end{equation}
we can repeat the preceding integration-by-parts argument to obtain, for real-valued $a$,
\begin{equation}\label{eq:filtered-ibp}
 \Real\langle D_\tau(ah),h\rangle_{L^2}
 =\frac12\langle[D_\tau,a]h,h\rangle_{L^2}.
\end{equation}
The nonlocal Fourier multiplier $D_\tau$ is not bounded (uniformly in $\tau$) from $L^2$ to $L^2$, whereas its commutator $[D_\tau,a]$ is bounded from $L^2$ to $L^2$ uniformly in $\tau$ (see \cref{lem:commutators}).
Here, the commutator $[D_\tau , a]$ plays the same role
as multiplication by $a_x$ in \cref{eq:burgers-energy}. For higher-order energy estimates, one can apply the $L^2$ identity \cref{eq:filtered-ibp} to the highest derivative of $h$, as in the splitting analysis.

An additional difficulty in the error estimate of the sEWI lies in the two-step error recursion. The two-step nature of the sEWI mixes the numerical solution at consecutive time steps such that \cref{eq:filtered-ibp} is not enough to yield the stability of the sEWI. This is then handled by an adapted energy method. Note that the identity \cref{eq:filtered-ibp} together with the uniform commutator bound provides a direct control (in the operator norm) of the self-adjoint part of the linearized nonlinearity $D_\tau M_a$, where $M_a$ represents the multiplication operator by $a$. Hence, we only need to handle the remaining skew-adjoint part, which can be written as a telescoping term up to a formally higher-order correction term. The telescoping term is directly incorporated into the modified energy (\cref{lem:energy-identity}) while the correction term requires a further estimate using the smoothing property provided by the intrinsic sEWI filter (\cref{lem:commutator-time,lem:K-time}). This energy method may be viewed as a nonlinear extension of the energy method used for a different two-step symmetric EWI for the Dirac equation in~\cite{FengXuYin2022}.

Another difficulty arises in establishing optimal spatial convergence. A direct comparison of the numerical solution with the Fourier projection of the exact solution typically leads to the loss of one order in the spatial error estimate due to the derivative nonlinearity~\cite{MadayQuarteroni1988,DD2022}. An optimal spatial convergence for the Fourier spectral semidiscretization was obtained in~\cite{DengMa2009} under additional temporal regularity. Here, we adopt a different approach by comparing the numerical solution with a smooth Fourier cutoff of the exact solution, which leads to a slightly different local truncation error. At intermediate frequencies where cancellation is incomplete, the smoothness of the cutoff allows us to avoid differentiating the factor carrying the highest frequency. This directly yields the optimal spatial order in the local truncation error estimate (\cref{lem:local_full}). This argument may be applicable to a broader class of equations with derivative nonlinearities and is thus of independent interest. 

The rest of the paper is organized as follows. Section~\ref{sec2} introduces the numerical
methods and states the main results. Section~\ref{sec:stability} establishes the nonlinear
energy and local error estimates for the time semidiscretization.
Section~\ref{sec:convergence} establishes the convergence of the semidiscretization with extension to the full discretization. The application of the proof framework to the CNLF scheme is explained in Section~\ref{app:cnlf} and the numerical results are presented in Section~\ref{sec:numexa}.
Finally, some conclusions are drawn in Section~\ref{sec:conclusion}.

\noindent \textbf{Notation.} Throughout the paper, $C$ denotes a generic positive constant independent
of the time step size $\tau$ and mesh size $h$, and $A\lesssim B$ means $A\le CB$.
For a Fourier symbol $m$, define the Fourier multiplier
\begin{equation}\label{eq:Op-def}
 (\Op(m)v)(x)=\sum_{k\in\Z}m(k)\widehat v_k\e^{\ii kx},\qquad
 \widehat v_k=\frac1{2\pi}\int_{-\pi}^{\pi}v(x)\e^{-\ii kx}\,\dd x.
\end{equation}
We use the inner products
\begin{equation}\label{eq:inner-products}
 \langle v,w\rangle_{L^2}=\int_{\mathbb T}v\overline w\,\dd x,
 \qquad
 \langle v,w\rangle_{H^1}
 =\langle v,w\rangle_{L^2}+\langle v_x,w_x\rangle_{L^2}.
\end{equation}
The associated norms are denoted by $\|\cdot\|_{L^2}$ and $\|\cdot\|_{H^1}$.
For $s \in \R$, the $H^s$-norm is defined as $\|v\|_{H^s}^2:=2 \pi \sum_{k\in\Z}\langle k\rangle^{2s}|\widehat v_k|^2$,
where $\langle k\rangle:=(1+k^2)^{1/2}$, which agrees with \eqref{eq:inner-products} at $s=0,1$.

\section{Numerical method}
\label{sec2}
\subsection{A temporal semidiscretization by the sEWI}
We briefly present the derivation of the sEWI for gKdV equations below, which follows exactly the same construction as the sEWI for the NLSE in~\cite{BaoWang2024}. This demonstrates the generality and flexibility of the sEWI, which does not rely on the structure of the underlying dispersive operator or its nonlinearity.

For simplicity, we write $u(t)=u(x,t)$, and define the Airy group and the nonlinear flux by
\begin{equation}\label{eq:S-F-def}
	S(t)=\e^{-t\partial_x^3} = \Op(\e^{i tk^3}),\qquad
	F(v)=\frac{1}{p}v^p.
\end{equation}
By Duhamel's formula, the exact solution $u$ satisfies
\begin{equation}\label{eDuhamel}
u(t_n+\zeta)=S(\zeta) u(t_n) - \int_0^\zeta S(\zeta-\sigma)\partial_x F(u(t_n+\sigma))\mathrm{d} \sigma, \quad \zeta \in \mathbb{R}.
\end{equation}
Multiplying both sides of \eqref{eDuhamel} by $S(-\zeta)$, we obtain

\begin{equation}\label{eq1.3}
 S(-\zeta)u(t_n+\zeta)=u(t_n)- \int_0^\zeta S(-\sigma)\partial_x F(u(t_n+\sigma)) \mathrm{d} \sigma.
\end{equation}
Taking $\zeta=\pm\tau$ in \eqref{eq1.3}, subtracting one from the other, and multiplying $S(\tau)$ back, we get

\begin{equation}\label{eq1.6}
u(t_{n+1})-S(2\tau)u(t_{n-1})= -S(\tau)\int_{-\tau}^\tau S(-\sigma)\partial_x F(u(t_n+\sigma))\mathrm{d} \sigma.
\end{equation}
Adopting an exponential mid-point quadrature to the integral, we get
\begin{align}\label{eq1.8}
\int_{-\tau}^\tau S(-\sigma) \partial_x F(u(t_n+\sigma))\mathrm{d} \sigma & \approx \int_{-\tau}^\tau S(-\sigma) \partial_x F(u(t_n))\mathrm{d} \sigma=2\tau \Phi_\tau \partial_x F(u(t_n)),
\end{align}
where
\begin{equation}\label{eq:Phi-def}
 \Phi_\tau=\Op\bigl(\sinc(\tau k^3)\bigr),\qquad
 \sinc(z)=\frac{\sin z}{z},\qquad \sinc(0)=1.
\end{equation}
The symbol is real and has absolute value at most one on $\Z$.
Thus $\Phi_\tau$ is self-adjoint and bounded on every $H^s_{\per}$. This property is essential to
the nonlinear stability estimate in \cref{prop:filtered-energy}.
Plugging \eqref{eq1.8} into \eqref{eq1.6} yields
\begin{equation}\label{eq1.10}
u(t_{n+1}) \approx S(2\tau) u(t_{n-1})- 2\tau S(\tau) \Phi_\tau \partial_x F(u(t_n)).
\end{equation}

Let $u^n(\cdot)$ be the approximation of $u(\cdot, t_n)$ for $n \geq 0$. Then the sEWI reads
\begin{equation}\label{eq:sEWI}
\begin{aligned}
u^{n+1} & =S(2\tau)u^{n-1}-2\tau S(\tau) \Phi_\tau \partial_x F(u^n), \quad n \geq 1, \\
u^0 & =u_0, \quad u^1 = u(t_1).
\end{aligned}
\end{equation}
For simplicity, we assume that $u(t_1)$ is known for the first step.
The error estimates below also hold for a starting value satisfying
\begin{equation}\label{eq:semi-start}
 \|u(t_1)-u^1\|_{L^2}\lesssim\tau^2,\qquad
 \|u(t_1)-u^1\|_{H^1}\lesssim\tau^{5/3},
\end{equation}
which is satisfied, for example, by an exponential Euler starting value.

\subsection{Full discretization by the Fourier spectral method}
For the Fourier spectral discretization, assume for notational convenience that $N$ is even, set $h=2\pi/N$, and define
\[
   \T_N=\{k\in\Z:|k| < N/2\},
   \qquad
   X_N=\operatorname{span}\{\e^{\ii kx}: k\in\T_N\}.
\]
The symmetric index set ensures that the projection preserves real-valuedness. Let
$P_N:L^2(\mathbb T)\to X_N$ be the $L^2$-projection operator. Denote by $u_N^n \in X_N$ the fully discrete numerical solution approximating
$u(t_n)$. The sEWI Fourier spectral method (sEWI-FS) reads
\begin{equation}\label{eq:sEWI-FS}
\begin{aligned}
u_N^{n+1}&=S(2\tau)u_N^{n-1}-2\tau S(\tau)\Phi_\tau \partial_x P_N F(u_N^n),\qquad n\ge1,\\
   u_N^0&=P_Nu_0, \quad u_N^1=P_N u(t_1).
\end{aligned}
\end{equation}
Again, we use the projected exact solution for the first step for simplicity.
The same error estimates hold for a starting value satisfying
\begin{equation}\label{eq:full-start}
 \|P_Nu(t_1)-u_N^1\|_{L^2}\lesssim\tau^2+h^7,\qquad
 \|P_Nu(t_1)-u_N^1\|_{H^1}\lesssim\tau^{5/3}+h^6.
\end{equation}
In practice, $P_N F(v)$ can be computed using a padded FFT.

The semidiscretization \cref{eq:sEWI} and the full discretization \cref{eq:sEWI-FS} are both time-symmetric in the sense that
the schemes remain unchanged under $\tau\mapsto-\tau$ and $n+1\leftrightarrow n-1$. With the displayed starting values, the schemes also preserve the mass (or the zero mode).

\subsection{Main results}\label{sec:main-results}
Let $0<T<T_{\mathrm{max}}$, where $T_{\mathrm{max}}$ is the maximal
existence time of the exact solution. Assume that the solution of
\cref{e1.1} satisfies
\begin{equation}\label{eq:assump}
 u\in C([0,T];H^7_{\per})\cap C^1([0,T];H^4_{\per})
       \cap C^2([0,T];H^1_{\per}).
\end{equation}

Let $u^n$ be obtained from the sEWI \cref{eq:sEWI}.
\begin{theorem}[Semidiscretization]\label{thm:semi}
Under \cref{eq:assump}, there exists $\tau_0>0$ sufficiently small such that for all $0 < \tau < \tau_0$, we have
\begin{equation}\label{eq:semi-error}
 \|u(t_n)-u^n\|_{L^2}\lesssim \tau^2,
 \qquad 0\le n\tau\le T.
\end{equation}
\end{theorem}

Let $u^n_N$ be obtained from the sEWI-FS \cref{eq:sEWI-FS}.
\begin{theorem}[Full discretization]\label{thm:full}
Under \cref{eq:assump}, there exist $\tau_0,h_0>0$ sufficiently small such that for all $0<\tau\le\tau_0$, $0<h\le h_0$, we have
\begin{equation}\label{eq:full-total-error}
 \|u(t_n)-u_N^n\|_{L^2}\lesssim \tau^2+h^7,
 \qquad\quad 0\le n\tau\le T.
\end{equation}
\end{theorem}
We remark again that there are no coupling conditions between $\tau$ and $h$ in \cref{thm:full}.

To obtain the error estimate in $L^2$, which is not an algebra in 1D, we follow the standard strategy~\cite{Lubich2008,HoldenLubichRisebro2013}: first establish a fractional-order error estimate in $H^1$ to control the $H^1$-norm of the numerical solution, which then allows us to obtain the optimal second-order convergence in the $L^2$-norm.

\section{Nonlinear energy estimate and local error}\label{sec:stability}

\subsection{Nonlinear energy estimates}\label{sec:nonlinear-stability}
In the following, we write $H^r$ with $r\in\{0,1\}$ to represent the $L^2$ and $H^1$ estimates in a unified way.
Define the filtered derivative
\begin{equation}\label{eq:D-def}
 D_\tau:=\Phi_\tau\partial_x,
\end{equation}
such that
\begin{equation}\label{eq:qtau}
 \tau D_\tau=\Op(\ii q_\tau), \qquad q_\tau(\xi):=\tau\xi\sinc(\tau\xi^3)
             =\frac{\sin(\tau\xi^3)}{\xi^2},\qquad q_\tau(0)=0.
\end{equation}
The symbol $q_\tau$ is real and odd, so $D_\tau$ is skew-adjoint. Also, we have the elementary estimates
\begin{align}
 |q_\tau(\xi)|&\le\min\{\tau|\xi|,|\xi|^{-2}\}\le\tau^{2/3}, \quad \xi \in \R,
       \label{eq:q-bounds}\\
 |q_\tau'(\xi)|&=\tau|3\cos(\tau\xi^3)-2\sinc(\tau\xi^3)|\le5\tau, \quad \xi \in \R.
       \label{eq:q-bounds2}
\end{align}

The estimate \cref{eq:q-bounds} directly gives the following bounds for $D_\tau$ by Parseval's identity.
\begin{lemma}\label{lem:D-strong}\label{lem:multiplier}
For $0 < \tau \leq 1$ and $r=0,1$,
\begin{align}
	&\|\tau D_\tau v\|_{H^r}\le\tau^{2/3}\|v\|_{H^r}, \label{eq:D-strong}\\
	&\|\tau D_\tau v\|_{H^r}\le\tau\|v\|_{H^{r+1}}. \label{eq:D-strong2}
\end{align}
\end{lemma}

The uniform derivative bound \cref{eq:q-bounds2} gives the following uniform commutator estimate for $D_\tau$.
\begin{lemma}\label{lem:commutators}
For $a\in H^2_{\per}$, $v\in L^2$, and $\tau>0$,
\begin{equation}\label{eq:commutator-L2}
 \|[D_\tau,a]v\|_{L^2}\lesssim \|a\|_{H^2}\|v\|_{L^2}.
\end{equation}
\end{lemma}
\begin{proof}
We only prove the inequality for trigonometric polynomials $a,v$. The general case follows from a density argument.   Taking the Fourier transform, noting $|q_\tau(k) - q_\tau(k_2)|\lesssim\tau|k-k_2|$ by \cref{eq:q-bounds2}, we have
\begin{equation}\label{eq:commutator-fourier}
 |\widehat{([D_\tau,a]v)}_k|
 =\left|\frac{i}{\tau}\sum_{k_1 + k_2 = k}
      (q_\tau(k)-q_\tau(k_2))\widehat a_{k_1}\widehat v_{k_2} \right| \lesssim \sum_{k_1 + k_2 = k} |k_1||\widehat a_{k_1}| |\widehat v_{k_2}|.
\end{equation}
Parseval's identity, Young's inequality and Cauchy inequality then give
\[
 \|[D_\tau,a]v\|_{L^2}
 \lesssim \| k \widehat a_k \|_{l_k^1} \|\widehat v_k\|_{l_k^2}
 \lesssim \|a\|_{H^2}\|v\|_{L^2},
\]
where for a sequence $(c_k)_{k \in \Z}$, $\| c_k \|_{l^p_k}$ denotes the discrete $l^p$-norm summing in $k$. This completes the proof.
\end{proof}

\begin{proposition}[Nonlinear energy estimates]\label{prop:filtered-energy}
Let $a\in H^2_{\per}$ be real-valued. For $0 < \tau \leq 1$,
\begin{equation}\label{eq:filtered-energy}
 |\Real\langle D_\tau(av),v\rangle_{H^r}|
 \lesssim \|a\|_{H^2}\|v\|_{H^r}^2,\qquad r=0,1.
\end{equation}
\end{proposition}
\begin{proof}
We first derive \cref{eq:filtered-ibp}, which follows from, recalling \cref{eq:commutator-leibniz} and that $D_\tau$ is skew-adjoint,
\begin{align*}
	\begin{aligned}
	    \Real\langle D_\tau(ah),h\rangle_{L^2}
	&=\Real\langle[D_\tau,a]h,h\rangle_{L^2}
	+\Real\langle D_\tau h,ah\rangle_{L^2}\\
	&=\Real\langle[D_\tau,a]h,h\rangle_{L^2}
	-\Real\langle h,D_\tau(ah)\rangle_{L^2}
	\end{aligned} \implies \cref{eq:filtered-ibp}.
\end{align*}
Applying \cref{eq:filtered-ibp} and \cref{lem:commutators} proves \eqref{eq:filtered-energy} for $r=0$.
For $r=1$, since $\partial_xD_\tau(av)=D_\tau(av_x)+D_\tau(a_xv)$, we have
\begin{equation}\label{eq:H1-identity}
 \begin{aligned}
 \Real\langle D_\tau(av),v\rangle_{H^1}
  =\Real\langle D_\tau(av),v\rangle_{L^2} + \Real\langle D_\tau(av_x),v_x\rangle_{L^2} + \Real\langle D_\tau(a_xv),v_x\rangle_{L^2}.
 \end{aligned}
\end{equation}
The first term is exactly the $r=0$ case. The second term can be estimated by applying \cref{eq:filtered-ibp} with $h = \partial_x v$, and using \cref{lem:commutators}.
For the last term, \eqref{eq:D-strong2} and the $H^1$ product estimate give
\[
 \|D_\tau(a_xv)\|_{L^2}
 \le\|a_xv\|_{H^1}\lesssim \|a\|_{H^2}\|v\|_{H^1}.
\]
This proves \eqref{eq:filtered-energy} for $r=1$.
\end{proof}

For a bounded operator $T$ on $H^r$, we denote its adjoint with respect to $H^r$ inner product by $T^{\ast,r}$, i.e.,
\[
 \langle Tv,w\rangle_{H^r}=\langle v,T^{\ast,r}w\rangle_{H^r},
 \qquad r=0,1.
\]
Thus, \cref{prop:filtered-energy} directly controls the self-adjoint part of $D_\tau M_a$ as shown below, where we use $M_a$ to denote the multiplication operator by $a$.
\begin{corollary}\label{cor:self-adjoint}
Let $a\in H^2_{\per}$ be real-valued. Then
\begin{equation}\label{eq:symmetric-part}
 \left\|\frac{D_\tau M_a+(D_\tau M_a)^{\ast,r}}{2}\right\|_{H^r\to H^r}
 \lesssim \|a\|_{H^2},\qquad r=0,1.
\end{equation}
\end{corollary}
\begin{proof}
For each fixed $\tau>0$, $D_\tau M_a$ is bounded on $H^r$.
Set $A_r=(D_\tau M_a+(D_\tau M_a)^{\ast,r})/2$, which is self-adjoint in $H^r$.
Its quadratic form satisfies
\[
 \langle A_rv,v\rangle_{H^r}
 =\Real\langle D_\tau (av),v\rangle_{H^r}.
\]
Therefore, \cref{prop:filtered-energy} gives
\[
 \|A_r\|_{H^r\to H^r}
 =\sup_{\|v\|_{H^r}=1}|\langle A_rv,v\rangle_{H^r}| = \sup_{\|v\|_{H^r}=1}|\Real\langle D_\tau (av),v\rangle_{H^r}|
 \lesssim \|a\|_{H^2},\qquad r=0,1.
\]
This completes the proof.
\end{proof}

\subsection{Local truncation error estimates}\label{sec:local-errors}
We estimate the temporal truncation errors in $L^2$- and $H^1$-norms in this subsection under the assumption \cref{eq:assump} on the exact solution.
Define the local truncation error
\begin{equation}\label{eq:eta_def}
	\eta^{n+1}:=u(t_{n+1})-\left(S(2\tau)u(t_{n-1})
	-2\tau S(\tau)\Phi_\tau\partial_xF(u(t_n))\right).
\end{equation}
\begin{lemma}[Local truncation error]\label{lem:local}
For $n\ge1$, $t_{n+1}\le T$ and $0<\tau\le1$, we have
\begin{equation*}
 \|\eta^{n+1}\|_{L^2}\lesssim \tau^3,\qquad
 \|\eta^{n+1}\|_{H^1}\lesssim \tau^{8/3}.
\end{equation*}
\end{lemma}
\begin{proof}
Direct computation gives
\[
 \partial_t\partial_x F(u(t))=\partial_x(u^{p-1}u_t),\qquad
 \partial_t^2\partial_x F(u(t))
 =\partial_x\bigl((p-1)u^{p-2}u_t^2+u^{p-1}u_{tt}\bigr).
\]
Standard product estimates yield, recalling the regularity assumption \cref{eq:assump},
\begin{equation}\label{eq:reg-time}
 \sup_{0\le t\le T}
 \bigl(\|\partial_t\partial_x F(u(t))\|_{H^3}
       +\|\partial_t^2\partial_x F(u(t))\|_{L^2}\bigr)\le C.
\end{equation}

By Duhamel's formula,
\begin{equation}\label{eq:eta-integral}
 \eta^{n+1}=-S(\tau)\int_{-\tau}^{\tau}S(-\sigma)
       \partial_x\bigl(F(u(t_n+\sigma))-F(u(t_n))\bigr) \dd\sigma.
\end{equation}
Taylor's expansion gives
\[
 \partial_x(F(u(t_n+\sigma))-F(u(t_n)))
 =\sigma\partial_t\partial_xF(u(t_n))+r_n(\sigma),
\]
where, by \cref{eq:reg-time},
\begin{equation*}
    \|r_n(\sigma)\|_{L^2}\lesssim \sigma^2 \sup_{0 \leq t \leq T} \| \partial_t^2 \partial_x F(u(t)) \|_{L^2} \lesssim \tau^2.
\end{equation*}
Then we have
\begin{align}
    \eta^{n+1}
    &= -S(\tau)\int_{-\tau}^{\tau}S(-\sigma)
       \sigma\partial_t\partial_xF(u(t_n)) \dd\sigma -S(\tau)\int_{-\tau}^{\tau}S(-\sigma) r_n(\sigma) \dd\sigma \notag \\
    &= -S(\tau)\int_{-\tau}^{\tau} (S(-\sigma)-I)
       \sigma\partial_t\partial_xF(u(t_n)) \dd\sigma -S(\tau)\int_{-\tau}^{\tau}S(-\sigma) r_n(\sigma) \dd\sigma,
\end{align}
where we use that the integral of $\sigma\partial_t\partial_xF(u(t_n))$ over the symmetric
interval vanishes. It follows that, using
$\|(S(-\sigma)-I)v\|_{L^2}\le |\sigma|\|v\|_{H^3}$, the isometry property of $S(t)$, and \cref{eq:reg-time},
\[
 \|\eta^{n+1}\|_{L^2}
 \lesssim \tau^3 \| \partial_t\partial_xF(u(t_n))\|_{H^3} + \tau \sup_{|\sigma| \leq \tau}\| r_n(\sigma) \|_{L^2} \lesssim \tau^3.
\]

Next, we derive the $H^1$-norm bound by interpolating between $L^2$ and $H^3$. For the $H^3$ bound, using \cref{eq:eta-integral} directly, we have
\[
 \|\eta^{n+1}\|_{H^3}
 \le\int_{-\tau}^{\tau}
       \|\partial_x(F(u(t_n+\sigma))-F(u(t_n)))\|_{H^3}\dd\sigma
 \lesssim \int_{-\tau}^{\tau}|\sigma|\dd\sigma\lesssim \tau^2.
\]
Interpolation between $L^2$ and $H^3$ gives
\[
 \|\eta^{n+1}\|_{H^1}
 \lesssim\|\eta^{n+1}\|_{L^2}^{2/3}
       \|\eta^{n+1}\|_{H^3}^{1/3}\lesssim \tau^{8/3}.
\]
The proof is thus completed.
\end{proof}

\section{Error estimates}\label{sec:convergence}
We prove the convergence for the semidiscretization scheme \cref{eq:sEWI} and extend it to the full discretization \cref{eq:sEWI-FS} in this section. We first derive a modified-energy identity for the error recursion. Then the error estimate can be established by the energy method.

\subsection{Modified energy for the error equation}\label{sec:energy-correction}
We define a modified energy and derive an energy identity in this subsection.

Let $u^n$ be the semidiscrete numerical solution of the sEWI \cref{eq:sEWI}. Define
\begin{equation}\label{eq:error-variables}
 U_n:=u(t_n),\qquad e^n:=U_n-u^n,\qquad z^n:=S(-t_n)e^n.
\end{equation}
Subtracting \cref{eq:sEWI} from \cref{eq:eta_def}, we get
\begin{equation}\label{eq:centered-error}
	S(-\tau)e^{n+1}-S(\tau)e^{n-1}
	=-2\tau D_\tau (F(U_n)-F(u^n))
	+S(-\tau)\eta^{n+1}.
\end{equation}
For the nonlinearity, we use an exact polynomial expansion:
\begin{equation}\label{eq:exact-polynomial}
	F(U_n)-F(u^n) = \frac{1}{p}(U_n^p - (U_n - e^n)^p) = U_n^{p-1}e^n+Q_n(e^n),
\end{equation}
where the remainder $Q_n(e^n)$ is given by
\begin{equation}\label{eq:Q_def}
	Q_n(e^n)=\frac{1}{p}\sum_{l=2}^p(-1)^{l+1}\binom pl U_n^{p-l}(e^n)^l.
\end{equation}
Note that $Q_n(e^n)$ is at least quadratic in $e^n$. Inserting \cref{eq:exact-polynomial} into \cref{eq:centered-error} and multiplying by $S(-t_n)$ on both sides, we obtain
\begin{equation}\label{eq:semi-z-rec}
	z^{n+1}-z^{n-1}=-K_nz^n + R^{n+1},\qquad n \geq 1,
\end{equation}
where we define
\begin{equation}\label{eq:K_def}
	K_n:=2\tau S(-t_n)D_\tau M_{a_n}S(t_n), \quad a_n:=U_n^{p-1},
\end{equation}
and the remainder
\begin{equation}\label{eq:R_def}
	R^{n+1}:= -2\tau S(-t_n)D_\tau Q_n(S(t_n)z^n) + S(-t_{n+1})\eta^{n+1}.
\end{equation}

For $R^{n+1}$, we have the following conditional estimate.
\begin{lemma}\label{lem:R_est}
	When $\| z^n \|_{H^1} \leq 1$, we have
	\begin{align}
		\|R^{n+1}\|_{H^1}&\leq C_s \tau^{2/3}\|z^n\|_{H^1}^2 + \| \eta^{n+1} \|_{H^1}, \label{eq:semi-remainder}\\
		\|R^{n+1}\|_{L^2}&\lesssim \tau \|z^n\|_{H^1}^2 + \| \eta^{n+1} \|_{L^2}. \label{eq:semi-remainder-L2}
	\end{align}
\end{lemma}
\begin{proof}
	From \cref{eq:R_def}, using \cref{eq:D-strong} for \cref{eq:semi-remainder} and \cref{eq:D-strong2} for \cref{eq:semi-remainder-L2} completes the proof.
\end{proof}

For $K_n$, we first note that $K_n$ is unitarily equivalent to $2\tau D_\tau M_{a_n}$. Hence, the estimate for $D_\tau$ in \cref{lem:D-strong,cor:self-adjoint}, and the regularity assumption \cref{eq:assump} give the following estimates:
\begin{align}
	&\|K_n\|_{H^r\to H^r} \lesssim \tau^{2/3},\label{eq:K-small}\\
	&\|K_n+K_n^{\ast,r}\|_{H^r\to H^r} \lesssim \tau.\label{eq:K-symmetric}
\end{align}
Though \cref{eq:K-small} is not enough to close the stability estimate since one does not have a full order in $\tau$, a full order of $\tau$ bound is available for its self-adjoint part. Thus, as already mentioned in the introduction, we shall decompose $K_n$ into self-adjoint and skew-adjoint parts, and handle them differently. For $r=0, 1$,
\begin{equation}
	K_n = A_n + B_n, \qquad A_n = A_{n, r}:=\frac{K_n+K_n^{\ast,r}}{2},\quad B_n = B_{n, r}:=\frac{K_n-K_n^{\ast,r}}{2},
\end{equation}
where $\| A_n \|_{H^r \to H^r} \lesssim \tau$ by \cref{eq:K-symmetric}, $B_n$ is skew-adjoint, and thus can be written as a telescoping term with some formally higher-order correction terms. That telescoping term is absorbed into the modified energy defined below:
\begin{equation}\label{eq:modified-energy}
 \cE^{n+1}_{r}=\|z^{n+1}\|_{H^r}^2+\|z^n\|_{H^r}^2
             +\Real\langle B_{n, r}z^n,z^{n+1}\rangle_{H^r},
\end{equation}
which, by \cref{eq:K-small}, has the following equivalence for small $\tau$:
\begin{equation}\label{eq:energy-equivalence}
	\cE^{n+1}_{r} \sim \|z^{n+1}\|_{H^r}^2+\|z^n\|_{H^r}^2.
\end{equation}
With \cref{eq:modified-energy}, we have the following energy identity for the error recurrence.
\begin{proposition}[Energy identity]\label{lem:energy-identity}
For $r=0, 1$, we have
\begin{equation}\label{eq:linear-energy-increment}
 \begin{aligned}
 \cE^{n+1}_{r}-\cE^n_{r}
 =&-\Real\langle A_{n, r}z^n,z^{n+1}+z^{n-1}\rangle_{H^r} + \Real\langle(B_{n, r}-B_{n-1, r})z^{n-1},z^n\rangle_{H^r}\\
 &+\Real\langle R^{n+1},z^{n+1}+z^{n-1}\rangle_{H^r},
 \qquad n\ge1.
 \end{aligned}
\end{equation}
\end{proposition}
\begin{proof}
Testing the error equation \cref{eq:semi-z-rec}
with $z^{n+1}+z^{n-1}$ in the corresponding $H^r$ inner product
and taking real parts, using $K_n=A_{n, r}+B_{n, r}$, we get
\begin{equation}\label{eq:endpoint-test}
 \begin{aligned}
 \|z^{n+1}\|_{H^r}^2-\|z^{n-1}\|_{H^r}^2
 =&-\Real\langle A_{n, r}z^n,z^{n+1}+z^{n-1}\rangle_{H^r} -\Real\langle B_{n, r}z^n,z^{n+1}+z^{n-1}\rangle_{H^r} \\
  &+\Real\langle R^{n+1},z^{n+1}+z^{n-1}\rangle_{H^r}.
 \end{aligned}
\end{equation}
For the term involving $B_{n, r}$ which is skew-adjoint in $H^r$, we write it into the telescoping form:
\begin{align}
 \Real\langle B_{n, r}z^n,z^{n+1}+z^{n-1}\rangle_{H^r}
 &=\Real\langle B_{n, r}z^n,z^{n+1}\rangle_{H^r} - \Real\langle z^n, B_{n, r}z^{n-1}\rangle_{H^r} \notag \\
 &=\Real\langle B_{n, r}z^n,z^{n+1}\rangle_{H^r} -\Real\langle B_{n-1, r}z^{n-1},z^n\rangle_{H^r} \notag \\
 &\quad-\Real\langle(B_{n, r}-B_{n-1, r})z^{n-1},z^n\rangle_{H^r}. \label{eq:skew-telescoping}
\end{align}
Plugging \cref{eq:skew-telescoping} into \eqref{eq:endpoint-test} proves \eqref{eq:linear-energy-increment}.
\end{proof}

It remains to estimate the time difference $B_{n, r}-B_{n-1, r}$, which is a higher-order correction of formal order $\tau^2$. However, such $O(\tau^2)$ bound may require additional differentiation and destroy the stability; instead, we prove an $O(\tau)$ bound below with no additional derivatives.
\begin{lemma}\label{lem:K-time}
	Under \cref{eq:assump}, for $0<\tau\le1$ and $1\leq n \leq T/\tau$,
	\begin{equation*}
		\|B_{n, r}-B_{n-1, r}\|_{H^r\to H^r}\lesssim \tau,\qquad r=0,1.
	\end{equation*}
\end{lemma}

The proof of \cref{lem:K-time} relies on the following commutator estimates.
\begin{lemma}\label{lem:commutator-time}
	For $0<\tau\leq1$, we have
	\begin{align}
		\|\tau D_\tau[\partial_x^3,a]v\|_{L^2}
		&\lesssim \|a\|_{H^3}\|v\|_{L^2}, \label{eq:Dcomm-L2}\\
		\|\tau D_\tau[\partial_x^3,a]v\|_{H^1}
		&\lesssim \|a\|_{H^2}\|v\|_{H^1}.\label{eq:Dcomm-H1}
	\end{align}
\end{lemma}

\begin{proof}
	We take $a,v$ to be trigonometric polynomials. The general cases follow from a density argument. Taking the Fourier transform gives
	\[
		\widehat{\bigl(\tau D_\tau[\partial_x^3,a]v\bigr)}_k
		=q_\tau(k)\sum_{k_1 + k_2 = k}(k^3-k_2^3)
		\widehat a_{k_1}\widehat v_{k_2}.
	\]
	By \cref{eq:q-bounds}, $|q_\tau(k)|\lesssim\langle k\rangle^{-2}$
	uniformly for $0<\tau\le1$. For the $L^2$ estimate, to avoid differentiating $v$, we expand $k^3-k_2^3$ in terms of $k$ and $k_1$:
	\[
		|q_\tau(k)(k^3-k_2^3)| \lesssim \frac{|k^3-k_2^3|}{\langle k\rangle^2} = \frac{|k^3-(k-k_1)^3|}{\langle k\rangle^2}
		\lesssim |k_1| + \frac{|k_1|^3}{\langle k\rangle^2}.
	\]
	Then we have
	\begin{align*}
		|\widehat{\bigl(\tau D_\tau[\partial_x^3,a]v\bigr)}_k|
		&\lesssim \sum_{k_1 + k_2 = k} |k_1 \widehat a_{k_1}| |\widehat v_{k_2}| + \langle k \rangle^{-2} \sum_{k_1 + k_2 = k} |k_1^3 \widehat a_{k_1}| |\widehat v_{k_2}|.
	\end{align*}
	Parseval's identity, Young's inequality, and Cauchy inequality then give
	\begin{align}
		\| \tau D_\tau[\partial_x^3,a]v \|_{L^2}
		\lesssim \|\widehat{\bigl(\tau D_\tau[\partial_x^3,a]v\bigr)}_k\|_{l^2_k}
		&\lesssim \|k \widehat{a}_k\|_{l^1_k} \| \widehat v_k \|_{l^2_k} + \| \langle k \rangle^{-2} \|_{l^2_k} \| \sum_{k_1 + k_2 = k} |k_1^3 \widehat a_{k_1}| |\widehat v_{k_2}| \|_{l^\infty_k} \notag \\
		&\lesssim \| a \|_{H^2} \| v \|_{L^2} + \| k^3 \widehat{a}_k \|_{l^2_k}\| \widehat v_k \|_{l^2_k} \lesssim \| a \|_{H^3} \| v \|_{L^2}.
	\end{align}

	For the $H^1$ estimate, we use $k^3-k_2^3=k_1(k^2+kk_2+k_2^2) = k_1(k^2+kk_2+k_2(k-k_1))$ to obtain
	\[
		|\langle k \rangle q_\tau(k)(k^3-k_2^3)|
		\lesssim \frac{|k^3-k_2^3|}{\langle k\rangle} \lesssim |k_1| |k| + |k_1||k_2| + \frac{|k_1|^2|k_2|}{\langle k \rangle} \lesssim |k_1|^2 + |k_1||k_2| + \frac{|k_1|^2|k_2|}{\langle k \rangle} .
	\]
	Then we have
	\begin{align*}
		|\langle k\rangle \widehat{\bigl(\tau D_\tau[\partial_x^3,a]v\bigr)}_k|
		&\lesssim \sum_{k_1+k_2=k}|k_1^2\widehat a_{k_1}||\widehat v_{k_2}|
		+\sum_{k_1+k_2=k}|k_1\widehat a_{k_1}| |k_2\widehat v_{k_2}| +\langle k\rangle^{-1}\sum_{k_1+k_2=k}|k_1^2 \widehat a_{k_1}| |k_2 \widehat v_{k_2}|.
	\end{align*}
	Similarly, Parseval's identity, Young's inequality, and Cauchy inequality give
	\begin{align*}
		\|\tau D_\tau[\partial_x^3,a]v\|_{H^1}
		&\lesssim \|k^2\widehat a_k\|_{l^2_k}\|\widehat v_k\|_{l^1_k}
		+\|k\widehat a_k\|_{l^1_k}\|k \widehat v_k\|_{l^2_k}+\|\langle k\rangle^{-1}\|_{l^2_k}
		\Bigl\|\sum_{k_1+k_2=k}|k_1^2 \widehat a_{k_1}||k_2\widehat v_{k_2}|\Bigr\|_{l^\infty_k}\\
		&\lesssim \|a\|_{H^2}\|v\|_{H^1}
		+\|k^2\widehat a_k\|_{l^2_k}\|k\widehat v_k\|_{l^2_k}
		\lesssim \|a\|_{H^2}\|v\|_{H^1}.
	\end{align*}
	The proof is thus completed.
\end{proof}

\begin{proof}[Proof of \cref{lem:K-time}]
	It suffices to establish the same estimate for $K_n - K_{n-1}$. We define
	\[
	K(t):=2\tau S(-t)D_\tau M_{a(t)}S(t), \quad a(t)=u(t)^{p-1}.
	\]
	Then $K(t_n)=K_n$. Hence,
	\begin{equation}\label{eq:K-derivative}
		(K_n - K_{n-1})v = \int_{t_{n-1}}^{t_n}K'(t)v \rmd t,
	\end{equation}
	where direct differentiation gives
	\begin{equation}
		K'(t)v
		=2\tau (S(-t)D_\tau (a'(t)S(t)v) + S(-t)D_\tau[\partial_x^3,a(t)]S(t)v) =: T_1 + T_2.
	\end{equation}
	For $T_1$, \cref{eq:D-strong} gives, recalling \cref{eq:assump},
	\begin{equation}
		\| T_1 \|_{H^r} \lesssim \tau^{2/3}\| a'(t) S(t) v \|_{H^r} \lesssim \tau^{2/3} \| a'(t) \|_{H^1} \| v \|_{H^r} \lesssim \| v \|_{H^r}, \quad r=0, 1.
	\end{equation}
	For $T_2$, by \cref{lem:commutator-time}, recalling again \cref{eq:assump}, we have
	\begin{equation}
		\| T_2 \|_{H^r} \lesssim \| v \|_{H^r}, \quad r=0, 1.
	\end{equation}
	The proof is thus completed.
\end{proof}

\subsection{Error estimate for the semidiscretization}\label{sec:semi-convergence}
We combine the modified-energy identity and the estimates in
Section~\ref{sec:energy-correction} to prove \cref{thm:semi}.
We first establish fractional convergence in $H^1$ and then use this
bound to control the nonlinear remainder in the $L^2$ estimate.

\begin{proof}[Proof of Theorem~\ref{thm:semi}]
From \cref{eq:linear-energy-increment}, for sufficiently small $\tau$, \cref{eq:K-symmetric,lem:K-time} give, by Cauchy--Schwarz and Young's inequality, recalling the energy equivalence
\cref{eq:energy-equivalence},
\begin{equation}\label{eq:energy-forcing}
 \cE_r^{n+1}-\cE_r^n
 \lesssim \tau(\cE_r^{n+1}+\cE_r^n)
       +\tau^{-1}\|R^{n+1}\|_{H^r}^2,\qquad r=0,1.
\end{equation}
By unitarity,
$\|z^n\|_{H^r}=\|e^n\|_{H^r}$ for $r=0,1$.
The exact starting values in \cref{eq:sEWI} give $z^0=z^1=0$, and the error estimate remains the same for a starting value satisfying \cref{eq:semi-start}.

We first prove the $H^1$ estimate. Assume inductively that
$\|z^j\|_{H^1}\le C_0\tau^{5/3}$ for $0\le j\le n$,
where $C_0$ is a constant to be chosen below. Choose $\tau_0\le1$ so that
$C_0\tau_0^{5/3}\le1$ and $C_sC_0\tau_0^{4/3}\le1$ where $C_s$ is the constant in \cref{eq:semi-remainder}. Then
\cref{eq:semi-remainder} and \cref{lem:local} imply, for $0<\tau\le\tau_0$,
 \begin{equation}
 \|R^{n+1}\|_{H^1} \le C_s\tau^{2/3}\|z^n\|_{H^1}^2+C\tau^{8/3} \le C_s C_0 \tau^{7/3}\|z^n\|_{H^1}+C\tau^{8/3}
 \le\tau\|z^n\|_{H^1}+C\tau^{8/3}.
 \end{equation}
Inserting the above into \cref{eq:energy-forcing} with $r=1$,
using $\|z^n\|_{H^1}^2\lesssim\cE_1^n$, and absorbing the term
$\tau\cE_1^{n+1}$ into the left-hand side yield
\begin{equation}\label{eq:energy-inequality}
 \cE_1^{n+1}\le(1+C\tau)\cE_1^n+C\tau^{13/3}.
\end{equation}
The constant in this inequality is independent of $C_0$.
Discrete Gronwall and \cref{eq:energy-equivalence} give
\[
 \cE_1^{n+1}\lesssim \tau^{10/3},\qquad
 \|z^{n+1}\|_{H^1}\leq C_T \tau^{5/3},
 \qquad t_{n+1}\le T,
\]
where $C_T$ is a constant depending on $u$ and $T$ but is independent of $C_0$.
Choose $C_0 \geq C_T$, and then choose $\tau_0$ to satisfy
the preceding smallness conditions. This closes the induction, and gives
\begin{equation}\label{eq:semi-H1-error}
 \|u(t_n)-u^n\|_{H^1}\lesssim \tau^{5/3},\qquad
 \sup_{0\le n\tau\le T}\|u^n\|_{H^1}\lesssim 1.
\end{equation}

We next prove the $L^2$ estimate. The $H^1$ bound just established
allows us to apply \cref{eq:semi-remainder-L2} at every step.
Together with \cref{lem:local}, it gives
\begin{equation}\label{eq:semi-L2-remainder}
 \|R^{n+1}\|_{L^2}
 \lesssim \tau\|z^n\|_{H^1}^2+\|\eta^{n+1}\|_{L^2}
 \lesssim \tau^{13/3}+\tau^3\lesssim \tau^3.
\end{equation}
Thus \cref{eq:energy-forcing} with $r=0$, followed by the same absorption, gives
\[
 \cE_0^{n+1}\le(1+C\tau)\cE_0^n+C\tau^5.
\]
Discrete Gronwall yields $\cE_0^n\lesssim \tau^4$.
By \cref{eq:energy-equivalence} and unitarity,
\[
 \|u(t_n)-u^n\|_{L^2}=\|z^n\|_{L^2}
 \lesssim\tau^2,
 \qquad 1\le n,\quad n\tau\le T.
\]
The estimate also holds at $n=0$ since $e^0=0$, completing the proof
of \cref{thm:semi}.
\end{proof}

\subsection{Extension to the full discretization}\label{sec:full-convergence}
We extend the error estimate to the fully discrete scheme \cref{eq:sEWI-FS} in this subsection.

The usual strategy in deriving fully discrete error estimate is to compare the fully discrete numerical solution $u^n_N$ with $P_N u(t_n)$. However, a direct estimate of this comparison typically results in the loss of one spatial convergence order~\cite{MadayQuarteroni1988,DD2022}. Instead, we compare the numerical solution with a smooth Fourier cutoff of the exact solution to avoid such loss. Let $\chi \in C^\infty_c(\R)$ be a real-valued even function satisfying $0 \leq \chi \leq 1$ and
\begin{equation*}
	\chi(x) = \left\{
	\begin{aligned}
		&1, && |x| \leq 1/2, \\
		&0, &&  |x| \geq 1.
	\end{aligned}
	\right.
\end{equation*}
Define a smooth frequency cutoff operator
\begin{equation}
	\Pi_N := \Op(\chi_N(k)), \qquad \chi_N(k) := \chi(2k/N).
\end{equation}
We have the same projection error estimates for $\Pi_N$ as those for $P_N$:
\begin{equation}\label{eq:PiN-approx}
	\| v - \Pi_N v \|_{H^r} + \| \Pi_N v - P_N v \|_{H^r} \lesssim h^{s-r} \| v \|_{H^s}, \qquad 0 \leq r \leq s.
\end{equation}
In addition, we have
\begin{equation}\label{eq:PiN_prop}
	\Pi_N P_N = P_N \Pi_N = \Pi_N.
\end{equation}
We also have the following estimate for $\chi_N$.
\begin{lemma}\label{lem:chi_diff}
	Let $k_1, \cdots, k_p \in \Z$. For $j=1, \cdots, p$, we have
	\begin{equation*}
		|\chi_N(k_1 + \cdots + k_p) - \chi_N(k_1) \cdots \chi_N(k_p)|
		\lesssim \frac{1}{N}\sum_{\substack{1\leq l\leq p\\ l\neq j}} |k_l|.
	\end{equation*}
	Moreover, if $\max\{|k_1|, \cdots, |k_p|\} \leq N/(4p)$, then
	$\chi_N(k_1 + \cdots + k_p) = \chi_N(k_1) \cdots \chi_N(k_p) = 1$.
\end{lemma}

\begin{proof}
	By symmetry, it suffices to consider $j=1$. Recalling the definition of $\chi_N$, we have, by the mean value theorem,
	\begin{equation*}
		|\chi_N(k)-\chi_N(l)| \leq \frac{2}{N}\|\chi'\|_{L^\infty}|k-l|, \qquad k,l\in\Z.
	\end{equation*}
	Noting that $\chi_N(0)=1$ and $|\chi_N(k)|\leq\|\chi\|_{L^\infty}$, we obtain by telescoping
	\begin{align*}
		&|\chi_N(k_1 + \cdots + k_p) - \chi_N(k_1) \cdots \chi_N(k_p)| \\
		&\quad \leq |\chi_N(k_1 + \cdots + k_p) - \chi_N(k_1)|
		+ \sum_{l=2}^p |\chi_N(k_1) \cdots \chi_N(k_{l-1})|\,|\chi_N(0)-\chi_N(k_l)| \\
		&\quad \lesssim \frac{1}{N}\left(|k_2 + \cdots + k_p| + \sum_{l=2}^p |k_l|\right)
		\lesssim \frac{1}{N}\sum_{l=2}^p |k_l|.
	\end{align*}
	If $\max\{|k_1|, \cdots, |k_p|\} \leq N/(4p)$, then $|k_1 + \cdots + k_p| \leq N/4$.
	The second assertion follows from $\chi_N(k)=1$ for $|k|\leq N/4$.
\end{proof}

Using $\Pi_N$, similar to \cref{eq:eta_def}, we define the full discretization local truncation error by
\begin{equation}\label{eq:eta_N_def}
	\begin{aligned}
		\eta_N^{n+1}:= \Pi_Nu(t_{n+1}) - \left(S(2\tau)\Pi_Nu(t_{n-1})-2\tau S(\tau)\Phi_\tau\partial_xP_NF(\Pi_Nu(t_n))\right),
	\end{aligned}
\end{equation}
and we have the following estimate.
\begin{lemma}[Local error]\label{lem:local_full}
Under \cref{eq:assump}, for $n\ge1$, $t_{n+1}\le T$, and $0<\tau\le1$,
\begin{equation}\label{eq:eta_N_bound}
 \|\eta_N^{n+1}\|_{L^2} \lesssim \tau(\tau^2+h^7), \qquad \|\eta_N^{n+1}\|_{H^1} \lesssim \tau(\tau^{5/3}+h^6).
\end{equation}
\end{lemma}
\begin{proof}
Recalling \cref{eq:eta_def,eq:eta_N_def,eq:PiN_prop}, we have
\begin{equation}
	\eta_N^{n+1} = \Pi_N \eta^{n+1} -2\tau S(\tau)\Phi_\tau\partial_xP_N(\Pi_N F(u(t_n))-F(\Pi_Nu(t_n))).
\end{equation}
Direct calculation gives
\begin{equation}
	\| \eta_N^{n+1} \|_{H^r} \lesssim \| \eta^{n+1} \|_{H^r} + \tau \| \partial_x P_N (\Pi_N F(u(t_n))-F(\Pi_Nu(t_n))) \|_{H^r}.
\end{equation}
By \cref{lem:local}, it remains to estimate
\begin{equation}
	\mathcal J:=\partial_x P_N (\Pi_N F(u(t_n))-F(\Pi_Nu(t_n))).
\end{equation}
We only consider the $L^2$-norm estimate, and the $H^1$-norm estimate follows immediately from the inverse inequality.

Taking the Fourier transform, we have, for $|k| < N/2$,
\begin{equation}
	\widehat {\mathcal J}_k = \frac{1}{p} ik\sum_{k = k_1+ \cdots +k_p} (\chi_N(k) - \chi_N(k_1) \cdots \chi_N(k_p)) \widehat{(u(t_n))}_{k_1} \cdots \widehat{(u(t_n))}_{k_p}.
\end{equation}
Note that $\widehat {\mathcal{J}}_k = 0$ when $|k| \geq N/2$. Moreover, by \cref{lem:chi_diff}, the summand vanishes whenever $\max\{|k_1|, \cdots, |k_p|\} \leq N/(4p)$.
Hence,
\begin{align}
	|\widehat {\mathcal J}_k|
	&\lesssim |k|1_{|k| < N/2} \sum_{\substack{k = k_1+ \cdots +k_p\\\max\{|k_1|, \cdots, |k_p|\} \geq N/(4p)}} |\chi_N(k) - \chi_N(k_1) \cdots \chi_N(k_p)| |\widehat{(u(t_n))}_{k_1}| \cdots |\widehat{(u(t_n))}_{k_p}| \notag \\
	&\lesssim \sum_{j=1}^p J_{k, j},
\end{align}
where, for $j = 1, \cdots, p$,
\begin{equation}
	J_{k, j}:=|k|1_{|k| < N/2} \sum_{\substack{k = k_1+ \cdots +k_p\\|k_j| = \max\{|k_1|, \cdots, |k_p|\} \geq N/(4p)}} |\chi_N(k) - \chi_N(k_1) \cdots \chi_N(k_p)| |\widehat{(u(t_n))}_{k_1}| \cdots |\widehat{(u(t_n))}_{k_p}|.
\end{equation}
For $J_{k, j}$, applying \cref{lem:chi_diff} with this choice of $j$ to avoid differentiating the highest frequency, we obtain
\begin{equation}
	J_{k, j} \lesssim \sum_{l \neq j} \sum_{\substack{k = k_1+ \cdots +k_p\\|k_j| = \max\{|k_1|, \cdots, |k_p|\} \geq N/(4p)}} |k_l| |\widehat{(u(t_n))}_{k_1}| \cdots |\widehat{(u(t_n))}_{k_p}|, \qquad j=1, \cdots, p.
\end{equation}
Young's inequality and Cauchy's inequality give
\begin{align}
	\| J_{k, j} \|_{l^2_k}
	&\lesssim (p-1) \| \widehat{(u(t_n))}_{k_j} 1_{|k_j| \geq N/(4p)} \|_{l^2_{k_j}} \| k_l \widehat{(u(t_n))}_{k_l} \|_{l^1_{k_l}} \| \widehat{(u(t_n))}_{k} \|_{l^1_{k}}^{p-2} \notag \\
	&\lesssim \frac{\| u(t_n) \|_{H^7}}{N^7} \| \partial_x u(t_n) \|_{H^{\frac{1}{2}+}} \| u(t_n) \|_{H^{\frac{1}{2}+}}^{p-2} \lesssim h^7.
\end{align}
Parseval's identity then yields
\begin{equation}
	\|  {\mathcal J} \|_{L^2} = \sqrt{2\pi} \| \widehat {\mathcal J}_k \|_{l^2_k} \lesssim \sum_{j=1}^p \| J_{k, j} \|_{l^2_k} \lesssim h^7.
\end{equation}
Inverse inequality gives
\begin{equation}
	\|  {\mathcal J} \|_{H^1} \lesssim \frac{1}{h} 	\| {\mathcal J} \|_{L^2} \lesssim h^6,
\end{equation}
which completes the proof.
\end{proof}

Then we derive the error equation for the fully discrete scheme. Set
\begin{equation}
	U_{N,n}:=\Pi_Nu(t_n), \quad e_N^n:=U_{N,n}-u_N^n, \quad z_N^n:=S(-t_n)e_N^n.
\end{equation}
The projected counterparts of $a_n$ and $Q_n$ in \cref{eq:K_def,eq:Q_def} are
\begin{equation}\label{eq:QN-def}
 a_{N,n}:=U_{N,n}^{p-1},\qquad
 Q_{N,n}(v):=\frac1p\sum_{l=2}^p(-1)^{l+1}\binom pl U_{N,n}^{p-l}v^l.
\end{equation}
Thus $F(U_{N,n})-F(U_{N,n}-v)=a_{N,n}v+Q_{N,n}(v)$.
Define the counterparts of \cref{eq:K_def,eq:R_def} by
\begin{align}
 K_{N,n}&=2\tau S(-t_n)D_\tau M_{a_{N,n}}S(t_n),
                                      \label{eq:KN-def}\\
 R_N^{n+1}&=-2\tau S(-t_n)D_\tau Q_{N,n}(S(t_n)z_N^n)
                      +S(-t_{n+1})\eta_N^{n+1}. \label{eq:full-remainder-def}
\end{align}
Subtracting the scheme \cref{eq:sEWI-FS} from \cref{eq:eta_N_def} gives
\begin{equation}\label{eq:full-z-rec}
	z_N^{n+1}-z_N^{n-1}=-P_NK_{N,n}z_N^n+P_N R_N^{n+1}.
\end{equation}
Moreover, we have the estimates for $K_{N, n}$:
\begin{equation}\label{eq:KN-estimates}
\begin{aligned}
&\|P_N K_{N,n} P_N \|_{H^r\to H^r} \lesssim \tau^{2/3}, \qquad \|P_N K_{N,n} P_N +(P_N K_{N,n} P_N)^{\ast,r}\|_{H^r\to H^r} \lesssim \tau, \\
&\|K_{N,n} -K_{N,n-1}\|_{H^r\to H^r} \lesssim \tau,\qquad r=0,1,
\end{aligned}
\end{equation}
and the estimates for $R_{N}^{n+1}$: when $\|z_N^n\|_{H^1}\leq1$,
\begin{align}
	\|R_N^{n+1}\|_{H^1}
	&\le C_s\min\{\tau^{2/3},\tau h^{-1}\}\|z_N^n\|_{H^1}^2
	+\|\eta_N^{n+1}\|_{H^1},
	\label{eq:full-remainder}\\
	\|R_N^{n+1}\|_{L^2}
	&\lesssim \tau\|z_N^n\|_{H^1}^2+\|\eta_N^{n+1}\|_{L^2}.
	\label{eq:full-remainder-L2}
\end{align}
These estimates follow from the semidiscrete estimates
\cref{eq:K-small,eq:K-symmetric,lem:K-time,lem:R_est} by replacing $u$ with $\Pi_Nu$,
and from the properties $\|P_N\|_{H^r\to H^r}\le1$,
$P_N^{\ast,r}=P_N$, and $P_N^2=P_N$.
For the additional $\tau h^{-1}$ bound in \cref{eq:full-remainder}, note that
$S(t_n)z_N^n=e_N^n\in X_N$ and each term in $Q_{N,n}(e_N^n)$ is a product
of $p$ functions in $X_N$. Hence $Q_{N,n}(e_N^n)\in X_{pN}$, and
\cref{eq:D-strong2} and the inverse estimate give
\[
 \|\tau D_\tau Q_{N,n}(e_N^n)\|_{H^1}
 \le\tau\|Q_{N,n}(e_N^n)\|_{H^2}
 \lesssim\tau h^{-1}\|Q_{N,n}(e_N^n)\|_{H^1}
 \lesssim\tau h^{-1}\|z_N^n\|_{H^1}^2.
\]
This alternative bound is needed in the bootstrap argument for the spatial error to retain a full $\tau$, and thus avoid introducing any step size restrictions coupling $\tau$ and $h$.

\begin{proof}[Proof of \cref{thm:full}]
Since $z_N^n\in X_N$, the operator acting on the error in
\cref{eq:full-z-rec} is $P_NK_{N,n}P_N$.
Following Section~\ref{sec:energy-correction}, set
\[
 A_{N,n,r}=\frac{P_NK_{N,n}P_N+(P_NK_{N,n}P_N)^{\ast,r}}2, \quad B_{N,n,r}=\frac{P_NK_{N,n}P_N-(P_NK_{N,n}P_N)^{\ast,r}}2,
 \qquad r=0,1.
 \]
By \cref{eq:KN-estimates} and the boundedness of $P_N$,
\[
 \|A_{N,n,r}\|_{H^r\to H^r}\lesssim\tau,\qquad
 \|B_{N,n,r}\|_{H^r\to H^r}\lesssim\tau^{2/3},\qquad
 \|B_{N,n,r}-B_{N,n-1,r}\|_{H^r\to H^r}\lesssim\tau.
\]
Define the modified energy
\begin{equation}\label{eq:full-modified-energy}
 \cE_{N,r}^{n+1}:=\|z_N^{n+1}\|_{H^r}^2+\|z_N^n\|_{H^r}^2
       +\Real\langle B_{N,n,r}z_N^n,z_N^{n+1}\rangle_{H^r}.
\end{equation}
Testing \cref{eq:full-z-rec} with $z_N^{n+1}+z_N^{n-1}$ in $H^r$
and using the skew-adjointness of $B_{N,n,r}$ as in
\cref{lem:energy-identity}, we obtain the fully discrete energy identity
\begin{equation}\label{eq:full-energy-increment}
 \begin{aligned}
 \cE_{N,r}^{n+1}-\cE_{N,r}^n =
 &-\Real\langle A_{N,n,r}z_N^n,z_N^{n+1}+z_N^{n-1}\rangle_{H^r} + \Real\langle(B_{N,n,r}-B_{N,n-1,r})z_N^{n-1},z_N^n\rangle_{H^r}\\
 &+\Real\langle R_N^{n+1},z_N^{n+1}+z_N^{n-1}\rangle_{H^r},
 \qquad r=0,1,\quad n\ge1.
 \end{aligned}
\end{equation}
For sufficiently small $\tau$, independently of $N$, the preceding operator bound for $B_{N, n, r}$ gives
\[
 \cE_{N,r}^{n+1}\sim\|z_N^{n+1}\|_{H^r}^2+\|z_N^n\|_{H^r}^2.
\]
Applying Cauchy--Schwarz and Young's inequality to
\cref{eq:full-energy-increment}, as in \cref{eq:energy-forcing}, therefore yields
\begin{equation}\label{eq:full-energy-forcing}
 \cE_{N,r}^{n+1}-\cE_{N,r}^n
 \lesssim \tau(\cE_{N,r}^{n+1}+\cE_{N,r}^n)
       +\tau^{-1}\|R_N^{n+1}\|_{H^r}^2,\qquad r=0,1.
\end{equation}

We again start with the fractional convergence in the $H^1$-norm. Set $\alpha=\tau^{5/3}+h^6$. By the unitarity of $S(t)$ and \cref{eq:PiN-approx}, we have, for $j=0,1$ and $r=0,1$,
\[
 \|z_N^j\|_{H^r}\leq \|(\Pi_N-P_N)u(t_j)\|_{H^r}+\|P_Nu(t_j)-u_N^j\|_{H^r}
 \leq Ch^{7-r}+\|P_Nu(t_j)-u_N^j\|_{H^r}.
\]
Since $u_N^0=P_Nu_0$, it follows from \cref{eq:full-start,lem:local_full} that
\[
 \|z_N^0\|_{H^1}+\|z_N^1\|_{H^1}\leq C_{\rm ini}\alpha,\qquad
 \|\eta_N^{n+1}\|_{H^1}\le C\tau\alpha.
\]
Assume inductively that $\|z_N^j\|_{H^1}\le C_0\alpha$ for $0\le j\le n$.
Choose $\tau_0,h_0\le1$ independently so that
\[
 C_0(\tau_0^{5/3}+h_0^6)\le1,\qquad
 C_sC_0(\tau_0^{4/3}+h_0^5)\le1,
\]
where $C_s$ is the constant in \cref{eq:full-remainder}. Using the $\tau^{2/3}$-bound in \cref{eq:full-remainder} for the temporal error, and the $\tau h^{-1}$-bound for the spatial error, we have
\[
 \begin{aligned}
 C_s\min\{\tau^{2/3},\tau h^{-1}\}\|z_N^n\|_{H^1}^2
 &\le C_s C_0\min\{\tau^{2/3},\tau h^{-1}\}
            (\tau^{5/3}+h^6)\|z_N^n\|_{H^1}\\
 &\le C_s C_0\tau(\tau^{4/3}+h^5)\|z_N^n\|_{H^1}
 \le\tau\|z_N^n\|_{H^1}.
 \end{aligned}
\]
Consequently, $\|R_N^{n+1}\|_{H^1}\le\tau\|z_N^n\|_{H^1}+C\tau\alpha$.
Absorption in \cref{eq:full-energy-forcing} with $r=1$ gives
\[
 \cE_{N,1}^{n+1}\le(1+C\tau)\cE_{N,1}^n+C\tau\alpha^2.
\]
Since $\cE_{N,1}^1\le C\alpha^2$, discrete Gronwall and energy equivalence
give $\|z_N^{n+1}\|_{H^1}\leq C_T\alpha$, with $C_T$ independent of $C_0$. Choose $C_0\geq\max\{C_{\rm ini},C_T\}$, and then choose $\tau_0,h_0$ as above. This closes the induction and proves
\begin{equation}\label{eq:full-H1-error}
 \|\Pi_Nu(t_n)-u_N^n\|_{H^1}\lesssim \tau^{5/3}+h^6,\qquad
 \sup_{0\le n\tau\le T}\|u_N^n\|_{H^1}\lesssim 1.
\end{equation}

With \cref{eq:full-H1-error}, we can directly prove the optimal second-order convergence in $L^2$. Set $\rho=\tau^2+h^7$. By \cref{eq:full-remainder-L2,eq:full-H1-error}
and \cref{lem:local_full},
\[
 \begin{aligned}
 \|R_N^{n+1}\|_{L^2} \lesssim \tau\|z_N^n\|_{H^1}^2+\|\eta_N^{n+1}\|_{L^2} \lesssim \tau(\tau^{5/3}+h^6)^2+\tau\rho
 \lesssim \tau\rho.
 \end{aligned}
\]
Thus \cref{eq:full-energy-forcing} with $r=0$, followed by absorption,
yields
\[
 \cE_{N,0}^{n+1}\le(1+C\tau)\cE_{N,0}^n+C\tau\rho^2.
\]
The above estimate for $z_N^j$ with $r=0$ and \cref{eq:full-start} give
$\|z_N^0\|_{L^2}+\|z_N^1\|_{L^2}\lesssim \rho$ and hence $\cE_{N,0}^1\leq C\rho^2$.
Discrete Gronwall and energy equivalence prove
\begin{equation}\label{eq:full-projected-error}
 \|\Pi_Nu(t_n)-u_N^n\|_{L^2}\lesssim \tau^2+h^7.
\end{equation}
Finally, by \cref{eq:PiN-approx,eq:full-projected-error}, we obtain
\[
 \|u(t_n)-u_N^n\|_{L^2}
 \leq \|u(t_n)-\Pi_Nu(t_n)\|_{L^2}+\|\Pi_Nu(t_n)-u_N^n\|_{L^2}
 \lesssim \tau^2+h^7,
\]
which proves \cref{eq:full-total-error}.
\end{proof}

\section{Extension to the CNLF scheme}\label{app:cnlf}
To show the broad applicability of our approach, we adopt the same proof idea to a symmetric two-step CNLF scheme as an application. The CNLF scheme has already been proposed and analyzed for the KdV equation with non-periodic boundary conditions~\cite{MaSun2001,Shen2003}. However, the proof relies essentially on the specific boundary conditions and cannot be directly generalized to the periodic problem considered here. For periodic problems, the CNLF scheme is considered in~\cite{DengMa2009} with no error analysis for the temporal discretization. Hence, we give a convergence proof for the CNLF scheme applied to the periodic gKdV equation which also demonstrates the generality of the proposed proof framework.

\subsection{The scheme and main results}
The CNLF semidiscretization reads
\begin{equation}\label{eq:A-cnlf}
 \begin{aligned}
 &\frac{u^{n+1}-u^{n-1}}{2\tau}
   +\partial_x^3\frac{u^{n+1}+u^{n-1}}2
   +\partial_xF(u^n)=0,\qquad n\ge1,\\
 &u^0=u_0,\qquad u^1=u(t_1).
 \end{aligned}
\end{equation}
With the same $X_N$ and $P_N$ as in Section~2, the CNLF Fourier spectral
method reads
\begin{equation}\label{eq:A-cnlf-FS}
 \begin{aligned}
 &\frac{u_N^{n+1}-u_N^{n-1}}{2\tau}
   +\partial_x^3\frac{u_N^{n+1}+u_N^{n-1}}2
   +\partial_xP_NF(u_N^n)=0,\qquad n\ge1,\\
 &u_N^0=P_Nu_0,\qquad u_N^1=P_Nu(t_1).
 \end{aligned}
\end{equation}

Assume that the exact solution satisfies
\begin{equation}\label{eq:A-assump}
 u\in C([0,T];H^9_{\per})\cap C^1([0,T];H^6_{\per})
       \cap C^2([0,T];H^3_{\per})\cap C^3([0,T];L^2).
\end{equation}
\begin{theorem}[CNLF semidiscretization]\label{thm:A-cnlf}
Under \cref{eq:A-assump}, there exists $\tau_0>0$ sufficiently small
such that the solution of \cref{eq:A-cnlf} satisfies
\begin{equation}\label{eq:A-errors}
 \|u(t_n)-u^n\|_{L^2}\lesssim\tau^2,\qquad
 0<\tau\le\tau_0,\quad 0\le n\tau\le T.
\end{equation}
\end{theorem}

\begin{theorem}[CNLF Fourier spectral discretization]\label{thm:A-cnlf-full}
Under \cref{eq:A-assump}, there exist $\tau_0,h_0>0$ sufficiently small
and independent of each other such that the solution of \cref{eq:A-cnlf-FS}
satisfies
\begin{equation}\label{eq:A-full-error}
 \|u(t_n)-u_N^n\|_{L^2}\lesssim\tau^2+h^9,\qquad 0\le n\tau\le T,
\end{equation}
for $0<\tau\le\tau_0$ and $0<h\le h_0$.
\end{theorem}

Compared to the sEWI, we need stronger regularity in \cref{eq:A-assump} for the CNLF scheme to obtain second-order temporal convergence. This is generally the case for dispersive equations that finite difference schemes require stronger regularity than exponential integrators.

\subsection{Error estimate}
We first rewrite the CNLF scheme in the same form as the sEWI. Define the Fourier multipliers
\begin{equation}\label{eq:A-operators}
 S_\tau=\Op\left(\frac{1+\ii\tau k^3}{\sqrt{1+\tau^2k^6}}\right),\qquad
 \Psi_\tau=\Op\bigl((1+\tau^2k^6)^{-1/2}\bigr),\qquad
 D_\tau^{\mathrm C}=\Psi_\tau\partial_x.
\end{equation}
Since $(I+\tau\partial_x^3)^{-1}=S_\tau\Psi_\tau$ and
$(I+\tau\partial_x^3)^{-1}(I-\tau\partial_x^3)=S_\tau^2$,
\cref{eq:A-cnlf} becomes
\begin{equation}\label{eq:A-cnlf-exp}
 u^{n+1}=S_\tau^2u^{n-1}
              -2\tau S_\tau\Psi_\tau\partial_xF(u^n),\qquad n\ge1.
\end{equation}
This is exactly the form of \cref{eq:sEWI}, with $S(\tau)$ and
$\Phi_\tau$ replaced by $S_\tau$ and $\Psi_\tau$, respectively.
The operator $S_\tau$ is unitary on every $H^s$, and $\Psi_\tau$
is a self-adjoint contraction operator. Since $\Psi_\tau$ commutes with
$\partial_x$, $D_\tau^{\mathrm C}$ is skew-adjoint. Consequently,
\cref{eq:filtered-ibp} remains true with $D_\tau^{\mathrm C}$ in place of
$D_\tau$. Preserving this skew-adjointness is one of the crucial requirements to extend
the proof to symmetric schemes such as the CNLF.

We use $U_n,e^n,a_n,Q_n$ as in
\cref{eq:error-variables,eq:K_def,eq:Q_def}, and define, in this section,
\begin{equation}\label{eq:A-error-variables}
 z^n=S_\tau^{-n}e^n,\qquad
 \eta^{n+1}=U_{n+1}-\bigl(S_\tau^2U_{n-1}
                   -2\tau S_\tau D_\tau^{\mathrm C}F(U_n)\bigr).
\end{equation}
Under \cref{eq:A-assump}, for $n\ge1$ and $t_{n+1}\le T$,
the local error satisfies
\begin{equation}\label{eq:A-local}
 \|\eta^{n+1}\|_{L^2}\lesssim\tau^3,\qquad
 \|\eta^{n+1}\|_{H^1}\lesssim\tau^{8/3}.
\end{equation}
Subtracting \cref{eq:A-cnlf-exp} gives the counterpart of
\cref{eq:centered-error}:
\begin{equation}\label{eq:A-centered-error}
 S_\tau^{-1}e^{n+1}-S_\tau e^{n-1}
 =-2\tau D_\tau^{\mathrm C}\bigl(F(U_n)-F(u^n)\bigr)
       +S_\tau^{-1}\eta^{n+1}.
\end{equation}
Using \cref{eq:exact-polynomial} and multiplying by $S_\tau^{-n}$,
we obtain exactly the recurrence \cref{eq:semi-z-rec}:
\begin{equation}\label{eq:A-error-rec}
 z^{n+1}-z^{n-1}=-K_nz^n+R^{n+1},
\end{equation}
where
\begin{equation}\label{eq:A-KR}
 K_n=2\tau S_\tau^{-n}D_\tau^{\mathrm C}M_{a_n}S_\tau^n, \qquad R^{n+1}=-2\tau S_\tau^{-n}D_\tau^{\mathrm C}Q_n(S_\tau^nz^n)
                   +S_\tau^{-(n+1)}\eta^{n+1}.
\end{equation}

The symbol of $\tau D_\tau^{\mathrm C}$ is $\ii q_\tau^{\mathrm C}$, where
\begin{equation}\label{eq:A-q}
 q_\tau^{\mathrm C}(\xi)=\frac{\tau\xi}{\sqrt{1+\tau^2\xi^6}},\qquad
 |q_\tau^{\mathrm C}(\xi)|\le\min\{\tau|\xi|,|\xi|^{-2}\}\le\tau^{2/3}, \qquad |(q_\tau^{\mathrm C})'(\xi)|\le2\tau.
\end{equation}
These symbol bounds and the preserved
identity \cref{eq:filtered-ibp} give the counterparts of
\cref{lem:D-strong,lem:commutators,prop:filtered-energy,cor:self-adjoint}
with $D_\tau^{\mathrm C}$ in place of $D_\tau$.
Under \cref{eq:A-assump}, unitary equivalence then gives
\begin{equation}\label{eq:A-K-estimates}
 \|K_n\|_{H^r\to H^r}\lesssim\tau^{2/3},\qquad
 \|K_n+K_n^{\ast,r}\|_{H^r\to H^r}\lesssim\tau.
\end{equation}
The main difference in the stability proof lies in the counterpart of
\cref{lem:K-time}. For the sEWI, differentiating the conjugated operator
leads to the commutator $[\partial_x^3,a]$. For the CNLF, we instead
estimate $M_a-S_\tau M_aS_\tau^{-1}$, which involves the nonlocal
operator $S_\tau$, directly in Fourier space.

\begin{lemma}\label{lem:A-K-time}
Under \cref{eq:A-assump}, let $K_n$ be defined by \cref{eq:A-KR}, and set
\[
 B_{n,r}=\frac{K_n-K_n^{\ast,r}}2.
\]
For $0<\tau\le1$, $1\le n\le T/\tau$, and $r=0,1$, we have
\begin{equation}\label{eq:A-B-time}
 \|B_{n,r}-B_{n-1,r}\|_{H^r\to H^r}\lesssim\tau.
\end{equation}
\end{lemma}
\begin{proof}
It suffices to establish the same estimate for $K_n-K_{n-1}$. Recalling \cref{eq:A-KR}, we have
\[
 K_n-K_{n-1}
 =2\tau S_\tau^{-n}D_\tau^{\mathrm C}M_{a_n-a_{n-1}}S_\tau^n + 2\tau S_\tau^{-n}D_\tau^{\mathrm C}
       (M_{a_{n-1}}-S_\tau M_{a_{n-1}}S_\tau^{-1})S_\tau^n.
\]
The estimate for the first term is immediate from the unitarity of $S_\tau$, the counterpart of \cref{eq:D-strong} for $\tau D^C_\tau$, and
$\|a_n-a_{n-1}\|_{H^1}\lesssim\tau$, which give an $O(\tau^{5/3})$ bound
in $H^r\to H^r$. We then estimate the second term.

Take $a,v$ to be trigonometric polynomials with the general cases following from a density argument as before. Put $s(x)=(1+\ii x)/\sqrt{1+x^2}$. Taking the Fourier transform gives
\[
 \widehat{\bigl(\tau D_\tau^{\mathrm C}
          (M_a-S_\tau M_aS_\tau^{-1})v\bigr)}_k
 =\ii q_\tau^{\mathrm C}(k)\sum_{k_1 + k_2 = k}
    \bigl(1-s(\tau k^3)\overline{s(\tau k_2^3)}\bigr)
    \widehat a_{k_1}\widehat v_{k_2}.
\]
Since $|s(x)|=1$ and $|s'(x)|=(1+x^2)^{-1}\le1$, we have
\[
 |1-s(\tau k^3)\overline{s(\tau k_2^3)}|
 =|s(\tau k^3)-s(\tau k_2^3)|\le\tau|k^3-k_2^3|.
\]
Thus
\[
 \left|\widehat{\bigl(\tau D_\tau^{\mathrm C}
          (M_a-S_\tau M_aS_\tau^{-1})v\bigr)}_k\right|
 \le\tau\sum_{k_1 + k_2 = k}|q_\tau^{\mathrm C}(k)(k^3-k_2^3)|
          |\widehat a_{k_1}||\widehat v_{k_2}|.
\]
By \cref{eq:A-q}, $|q_\tau^{\mathrm C}(k)|\lesssim\langle k\rangle^{-2}$.
The same estimates in the proof of \cref{lem:commutator-time}
therefore apply and give
\begin{equation}\label{eq:A-conjugation}
 \begin{aligned}
 \|\tau D_\tau^{\mathrm C}(M_a-S_\tau M_aS_\tau^{-1})v\|_{L^2}
 &\lesssim\tau\|a\|_{H^3}\|v\|_{L^2},\\
 \|\tau D_\tau^{\mathrm C}(M_a-S_\tau M_aS_\tau^{-1})v\|_{H^1}
 &\lesssim\tau\|a\|_{H^2}\|v\|_{H^1}.
 \end{aligned}
\end{equation}
Hence
\[
 \|K_n-K_{n-1}\|_{H^r\to H^r}\lesssim\tau,\qquad r=0,1,
\]
and the proof is completed by taking the adjoint and subtracting.
\end{proof}

With the above estimates, the proof of \cref{thm:A-cnlf} follows that of \cref{thm:semi}.
For the full discretization, we take $U_{N,n}=\Pi_Nu(t_n)$ and define $\eta_N^{n+1}$ as in \cref{eq:eta_N_def}, with $S(2\tau)$, $S(\tau)$ and $\Phi_\tau$ replaced by $S_\tau^2$, $S_\tau$ and $\Psi_\tau$, respectively. As in the proof of \cref{lem:local_full}, we have
\[
 \eta_N^{n+1}=\Pi_N\eta^{n+1}-2\tau S_\tau\Psi_\tau\mathcal J,\qquad
 \mathcal J=\partial_xP_N\big(\Pi_N F(u(t_n))-F(\Pi_Nu(t_n))\big).
\]
Under \cref{eq:A-assump}, the restriction $|k_j|\geq N/(4p)$ in the estimate of $J_{k,j}$ gives a factor $N^{-9}$ since $u(t_n)\in H^9$. Thus $\|\mathcal J\|_{H^r}\lesssim h^{9-r}$ for $r=0,1$. It follows from \cref{eq:A-local} that
\[
 \|\eta_N^{n+1}\|_{L^2}\lesssim\tau(\tau^2+h^9),\qquad
 \|\eta_N^{n+1}\|_{H^1}\lesssim\tau(\tau^{5/3}+h^8).
\]
By \cref{eq:PiN-approx,eq:A-cnlf-FS}, $\|U_{N,j}-u_N^j\|_{H^r}\lesssim h^{9-r}$ for $j=0,1$ and $r=0,1$.
Taking $\alpha=\tau^{5/3}+h^8$ and $\rho=\tau^2+h^9$ in the proof of \cref{thm:full} gives \cref{eq:A-full-error}.

\section{Numerical results}
\label{sec:numexa}
In this section, we show some numerical results to validate our error estimates and to demonstrate the superiority of the sEWI.
The numerical experiments are carried out on the more general form of \cref{e1.1} given below:
\begin{equation}\label{eq:gKdV_num}
    \partial_tu+\varepsilon\partial_x^3u+\frac{\lambda}{p}\partial_x(u^p)=0, \quad x \in \Omega,
\end{equation}
where $\varepsilon \neq 0$ and $\lambda \in \R$ are fixed constants. It is clear that the same error estimates hold for \cref{eq:gKdV_num}. To quantify the error, we introduce the following error function:
\[
e_{L^2}\left(t_n\right):=\left\|u(t_n)- u_N^n\right\|_{L^2}, \quad 0 \leq n \leq T / \tau.
\]

\subsection{Convergence test}
In this subsection, we verify the temporal and spatial convergence of the
sEWI-FS and CNLF-FS methods for the gKdV equation \cref{eq:gKdV_num} with $\varepsilon=1$, $p=2,3,4$, $\Omega = (-\pi, \pi)$, and $\lambda$ to be specified. The initial data is chosen as $u_0=v /\|v\|_{L^{\infty}} \in H^r(\mathbb{T})$, where
\begin{equation}\label{eq:ini}
    v(x)=\sum_{k\in\mathbb{Z}\setminus\{0\}}(-1)^k|k|^{-(r + 0.51)} e^{ikx}.
\end{equation}

\begin{figure}[!htbp]
    \centering
    \includegraphics[width=0.9\linewidth]{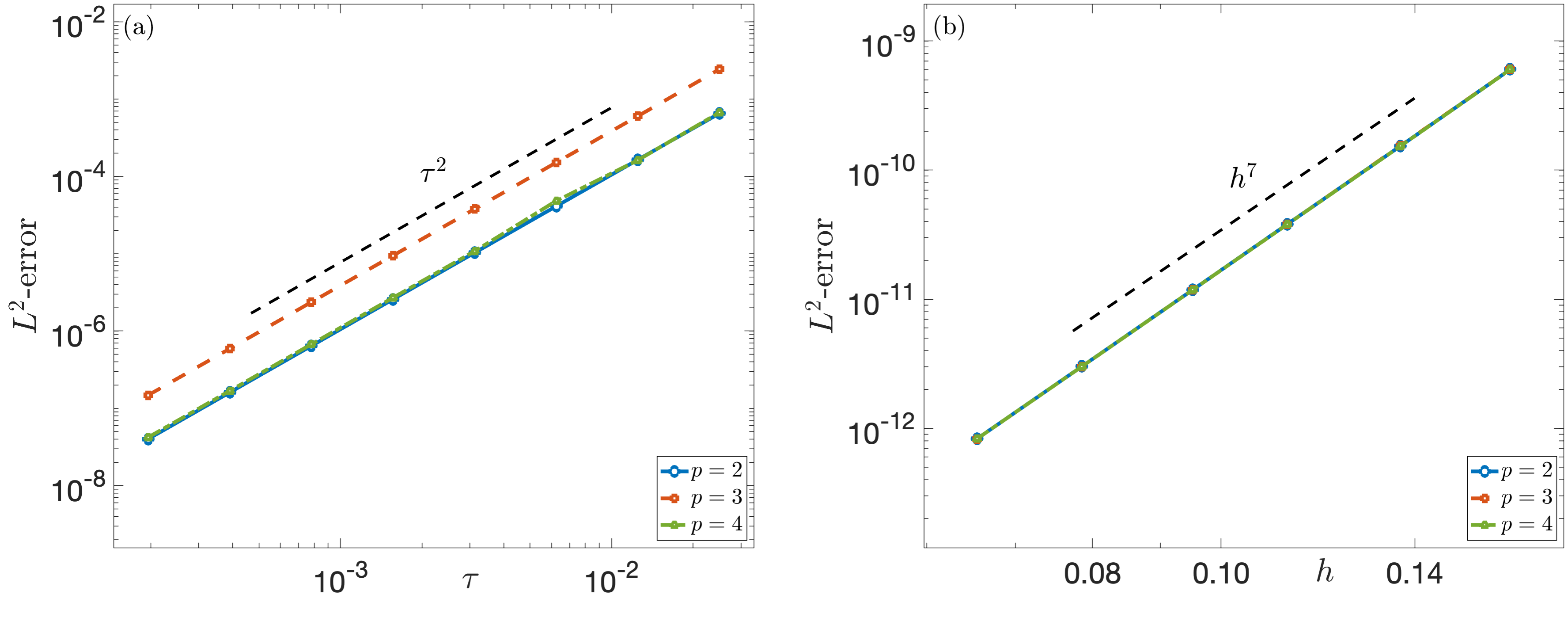}
    \vspace{-1em}
    \caption{$L^2$-errors of the sEWI-FS method for the gKdV equation \cref{eq:gKdV_num} with $p=2,3,4$ and $\lambda=1$ at $T=1$: (a) temporal errors and (b) spatial errors.}
    \label{fig:time_space_convergence}
\end{figure}

We start with the sEWI, and take $\lambda = 1$ in \cref{eq:gKdV_num}. We use $H^7$ initial data by choosing $r=7$ in \cref{eq:ini}, and the final time is set as $T=1$. The ``exact'' solutions are computed by sEWI-FS method \cref{eq:sEWI-FS} with $\tau=10^{-6}$ and $N=2^{12}$. The numerical solutions are computed by the sEWI-FS with $\tau=0.025/2^j,\ j=0,\ldots,7$. The numerical results are presented in \cref{fig:time_space_convergence}, which shows second-order temporal convergence and  seventh-order spatial convergence, confirming the error estimate in \cref{thm:semi,thm:full}.

\begin{figure}[!htbp]
    \centering
    \includegraphics[width=0.9\linewidth]{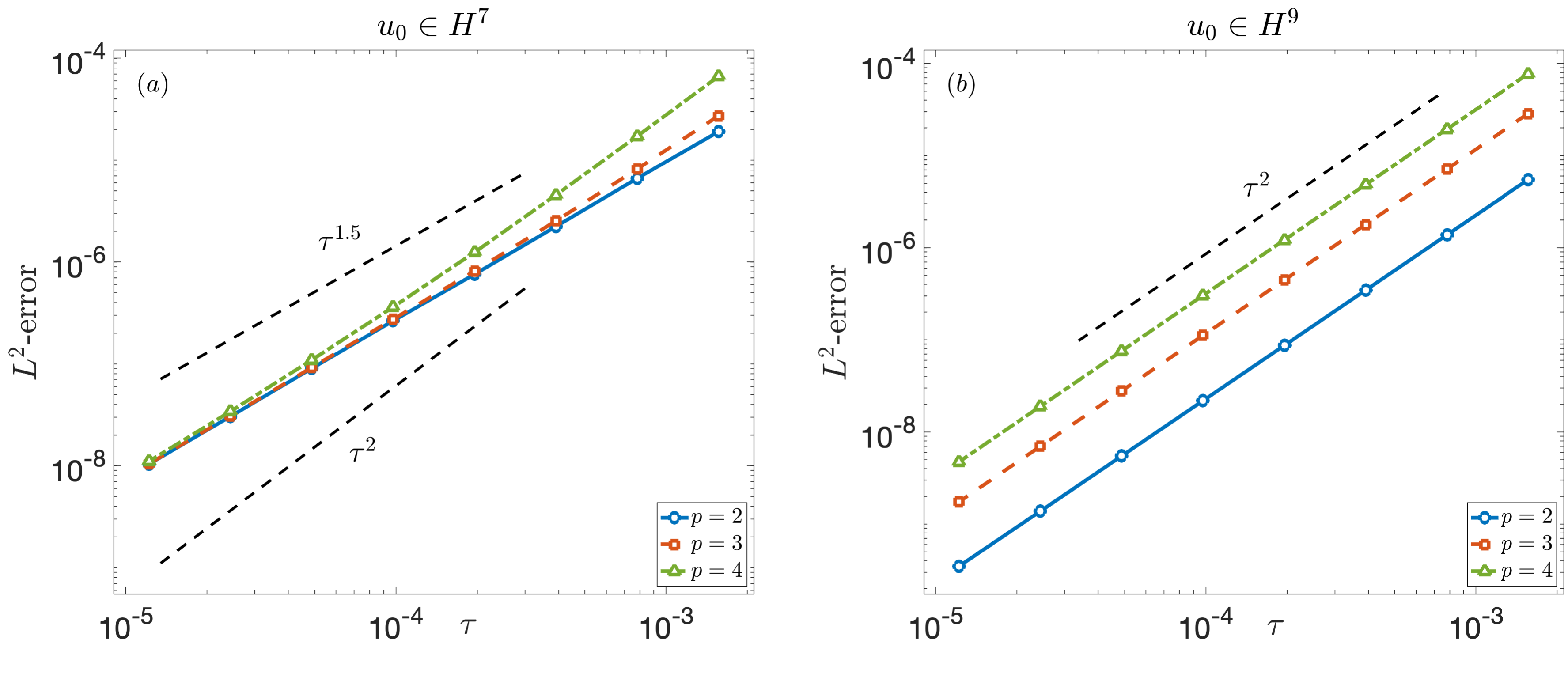}
    \vspace{-1em}
    \caption{Temporal $L^2$-errors of the CNLF Fourier spectral
    method for the gKdV equation \cref{eq:gKdV_num}
    with $p=2,3,4$ and $\lambda=0.1$ at $T=1$:
    (a) $H^7$ initial datum; (b) $H^9$ initial datum.}
    \label{fig:cnlf-time-convergence}
\end{figure}

We next examine the convergence of the CNLF scheme
\cref{eq:A-cnlf-FS}. The spatial convergence is always consistent with the regularity of the initial data as is the case of the sEWI, and is omitted. To demonstrate the higher regularity requirement of the CNLF compared to the sEWI, we present results for $H^7$ and $H^9$ initial data by choosing $r = 7 $ and $r = 9$ in \cref{eq:ini}. Moreover, since the regularity requirement comes mainly from the linear part, we set $\lambda = 0.1$ in \cref{eq:gKdV_num} to make the error from the linear flow more dominant in the total error. The numerical results are presented in \cref{fig:cnlf-time-convergence}. We see that the CNLF scheme is second-order convergent when the initial data is $H^9$, while there is a reduction of around $0.5$-order for $H^7$-initial data. This is consistent with our error estimates \cref{thm:A-cnlf,thm:A-cnlf-full}, and confirms that the CNLF has a stronger regularity requirement than the sEWI.

\subsection{Applications to soliton dynamics and comparison}
We perform some long-time simulations of soliton dynamics to demonstrate the advantage of the sEWI and the CNLF schemes. For comparison, we also present results for several second-order time integrators in the literature, including the Strang splitting~\cite{Strang1968,Yang2022}, a resonance-based exponential integrator (denoted by REI)~\cite{MaierhoferSchratz2026}, a recently proposed symmetric gauge-transformed exponential integrator (denoted by SGTEI)~\cite{LiWeiZhao2026}, and a nonsymmetric exponential Runge--Kutta method (denoted by ERK)~\cite{CoxMatthews2002}. Except for the ERK method, all the other methods are time-symmetric. In the implementation of the Strang splitting, we use two different approximations to the nonlinear subflow: (i) an implicit mid-point method with the same time step size $\tau$ (denoted by Strang-IM); (ii) the standard RK4 with time step $\widetilde \tau = \tau/k$, where $k$ is chosen such that the computational cost is similar to that of the implicit mid-point implementation (denoted by Strang-RK4)~\cite{MaierhoferSchratz2026}.  The nonlinear systems in the Strang-IM, REI, and SGTEI schemes are solved by the fixed-point iteration up to an error tolerance of $10^{-12}$, with the initial guess being the numerical solution at previous time steps.

The conserved energy for \cref{eq:gKdV_num} is given by Liu and Yi~\cite{Liu2016}
\[
E(u)=\int_{\Omega}
\left(\frac{\varepsilon}{2}|\partial_xu|^2
-\frac{\lambda}{p(p+1)}u^{p+1}\right)\,\mathrm{d}x.
\]
First, we consider the KdV case, and take in \cref{eq:gKdV_num}
\begin{equation}\label{eq:num1}
	p=2, \quad \varepsilon=1 / 24^2, \quad  \lambda=1, \quad \Omega=(0,1).
\end{equation}
The initial condition is chosen as
\begin{equation}\label{eq:ini1}
	u_0(x)=a \, \mathrm{cn}^2(4 K(m)(x-x_0)\mid m), \quad a =192 m \varepsilon K^2(m), \quad  x_0 = \frac{1}{2},  \quad m=0.9.
\end{equation}
Here $\mathrm{cn}(\cdot \mid m)$ denotes the Jacobi elliptic cosine function, and $K(m)$ is the complete elliptic integral of the first kind.
The corresponding exact cnoidal-wave solution is given in~\cite[Example~4.1]{Liu2016}. In this example, we take $N=128$ and $\tau=10^{-3}$ for the  computation. We set the final time to $T=200$. For the Strang-RK4 method, we choose $k=3$,
so that the time step for the RK4 solver is $\widetilde{\tau}=\tau/3$.

\begin{figure}[!htbp]
    \centering
    \includegraphics[width=0.95\linewidth]{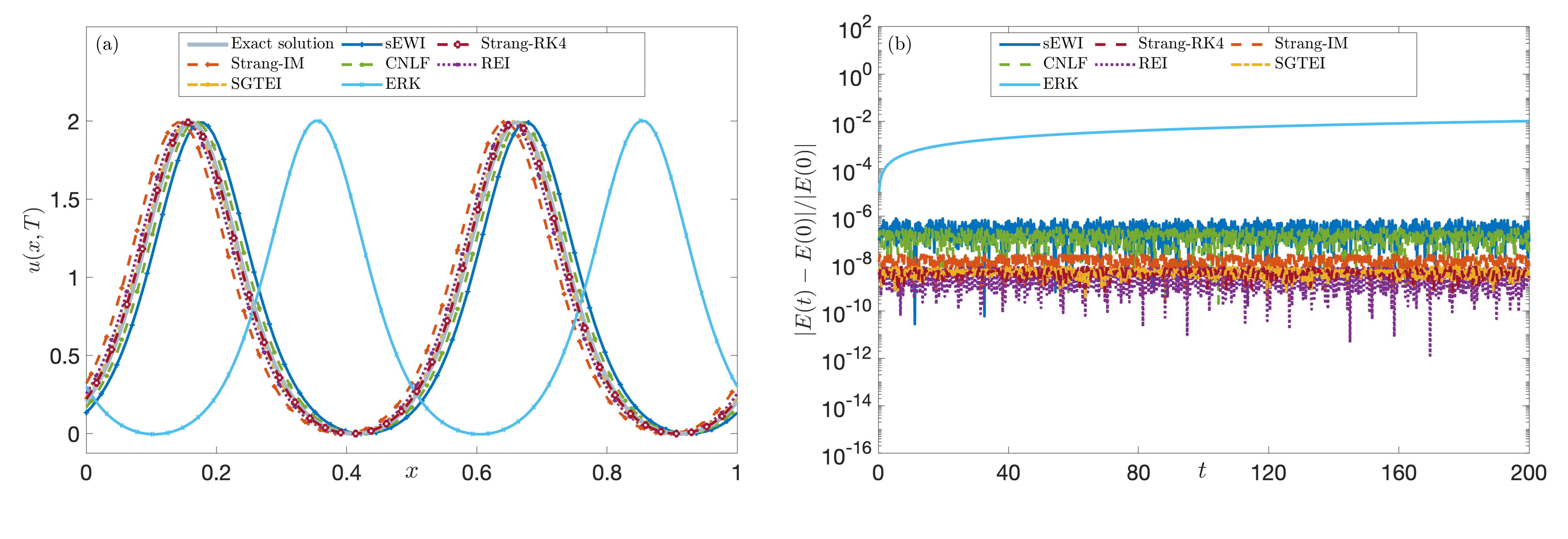}
    \vspace{-2em}
    \caption{Comparison of different methods for \cref{eq:gKdV_num} with \cref{eq:num1,eq:ini1}:
    (a) numerical solutions at $t = T$; (b) relative energy errors.}
    \label{fig:cnoidal-comparison}
\end{figure}

Figure~\ref{fig:cnoidal-comparison} presents the numerical solutions at $t = T = 200$ and the relative energy errors at different times $0 \leq t \leq T$.
From Figure~\ref{fig:cnoidal-comparison} (a), we see that only the non-symmetric ERK scheme exhibits a substantial phase displacement while the other five symmetric schemes (i.e., sEWI, CNLF, Strang, REI, and SGTEI) produce profiles close to the exact travelling wave. From Figure~\ref{fig:cnoidal-comparison} (b), the symmetric schemes all demonstrate a near conservation of energy. In contrast, the non-symmetric ERK displays a clear energy drift which grows in time.

To show the generality of the above observations, we consider another test on the mKdV equation~\cite[Eq.~(5.15)]{Yang2022}.
Its initial profile is
\begin{equation}\label{eq:ini2}
	B_{\alpha,\beta}(x,0)
	=
	2\sqrt{6}\beta\,\operatorname{sech}(\beta  x)
	\frac{
		\cos(\alpha x)-(\beta/\alpha)\sin(\alpha x)\tanh(\beta x)
	}{
		1+(\beta/\alpha)^2\sin^2(\alpha x)\operatorname{sech}^2(\beta x)
	},  \quad \alpha=3,  \quad \beta=1 .
\end{equation}
Following Yang~\cite{Yang2022}, we take in \cref{eq:gKdV_num}
\begin{equation}\label{eq:num2}
p=3,\quad \varepsilon=1,\quad \lambda=1,\quad
\Omega=(-10\pi,10\pi).
\end{equation}
We take $\tau=10^{-4}$ and $N=2^{10}$
for the computation. For the periodic computation, we use the periodized
breather
\[
B_L(x,t)=\sum_{m\in\mathbb{Z}}B_{\alpha,\beta}(x+mL,t),
\qquad L=20\pi,
\]
as the reference solution and take $u_0(x)=B_L(x,0)$.
Since $\alpha L=60\pi$, the periodic shifts affect
only the envelope and leave the carrier phase unchanged
modulo $2\pi$. At the final time $T=200$, the relative $L^2$-error between
$B_L(\cdot,T)$ and a refined periodic solution computed
by ETDRK4 with $N=2^{10}$ and $\tau=2.5\times10^{-5}$
is $4.85\times10^{-7}$.
We do not consider the REI for this mKdV test as it is designed for the KdV equation, and is not directly applicable to the mKdV equation. For the Strang-RK4 method, we choose $k=2$, so that the time step for the RK4 solver is $\widetilde{\tau}=\tau/2$.

\begin{figure}[!htbp]
    \centering
    \includegraphics[width=0.95\linewidth]{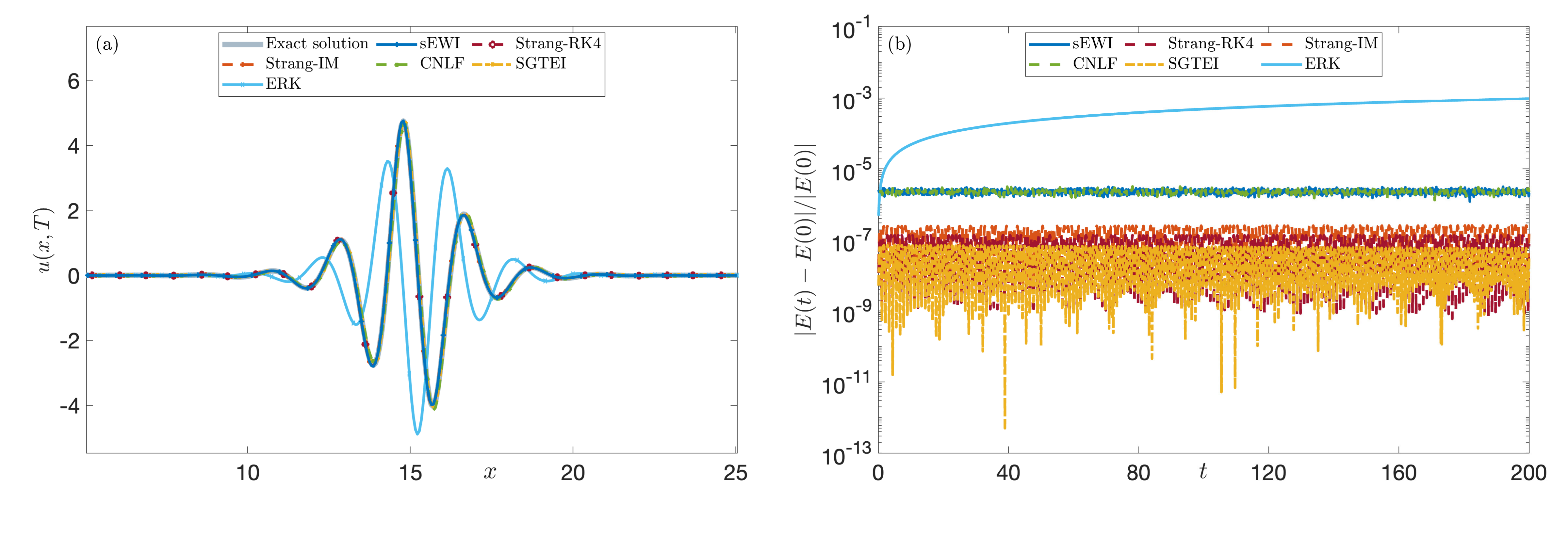}
    \vspace{-2em}
    \caption{Comparison of different methods for \cref{eq:gKdV_num} with \cref{eq:num2,eq:ini2}:
    (a) numerical solutions at $t = T$; (b) relative energy errors.}
    \label{fig:mkdv-breather-comparison}
\end{figure}

Figure~\ref{fig:mkdv-breather-comparison} presents the numerical solutions at $t=T=200$ and the relative energy errors at different times $0\leq t\leq T$.
The results in Figure~\ref{fig:mkdv-breather-comparison} are similar to those in Figure~\ref{fig:cnoidal-comparison}.

\begin{figure}[!htbp]
    \centering
    \includegraphics[width=0.95\linewidth]{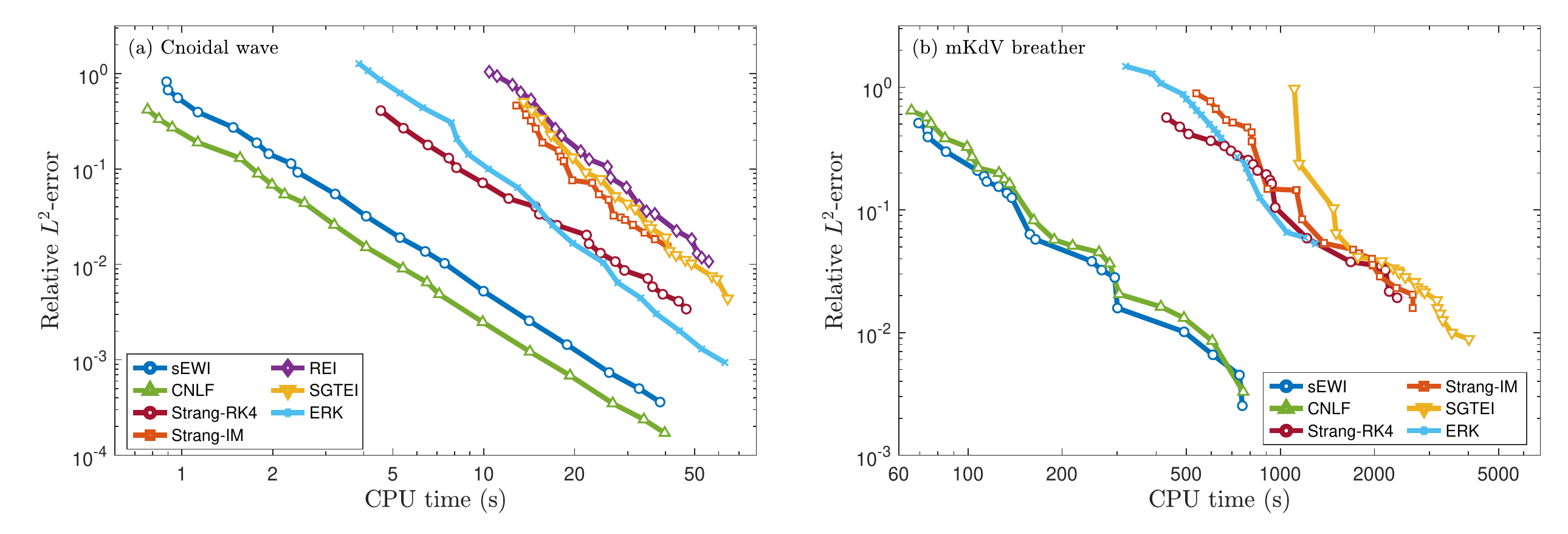}
    \vspace{-1em}
    \caption{Comparison of relative $L^2$-errors versus CPU time
    for different methods applied to \cref{eq:gKdV_num} at $t=T=200$
    with (a) the cnoidal-wave problem \cref{eq:num1,eq:ini1}
    and (b) the mKdV breather problem \cref{eq:num2,eq:ini2}.}
    \label{fig:cno-mkdv-cpu}
\end{figure}

Figure~\ref{fig:cno-mkdv-cpu} displays the relative $L^2$-errors versus CPU time on a logarithmic scale for the two test problems above. In both cases, the CNLF and sEWI schemes achieve a given accuracy with the lowest computational cost and exhibit very similar performance, whereas the non-symmetric explicit ERK scheme shows no clear advantage. Taken together with the numerical solution profiles and relative energy errors above, these results demonstrate the clear advantages of the proposed CNLF and sEWI methods for the periodic gKdV equation.

\section{Conclusion}
\label{sec:conclusion}
We applied and analyzed an explicit sEWI, previously proposed for the nonlinear Schr\"odinger equation, for the periodic gKdV equation. Under $H^7$-regularity assumptions, we rigorously proved optimal second-order temporal convergence in the $L^2$-norm and the error bound $O(\tau^2+h^7)$ for the Fourier spectral full discretization, without any coupling condition between $\tau$ and $h$, where $\tau$ is the time step size and $h$ is the mesh size. The analysis combines a nonlinear energy estimate for the filtered derivative nonlinearity with a modified energy argument. The same analytical framework was also extended to the CNLF scheme and its Fourier spectral full discretization. Numerical experiments were reported to validate our error estimates and to demonstrate superb long-time behavior of the sEWI and CNLF schemes, which are competitive with the other symmetric schemes in computational efficiency and achieve
higher accuracy than the non-symmetric schemes at comparable computational costs.

\section*{Acknowledgements}
Junqing Jia was supported by the National Natural Science Foundation of China
  (grants 12531020, 12120101001, and 12301516) and the Natural Science Foundation
  of Shandong Province (grant ZR2024QA159).

\section*{Use of generative AI}
The authors used ChatGPT (5.6-Sol, 6-Astra, 6.3-Astra) by OpenAI to assist in exploratory mathematical discussions, checking the correctness of the proofs, and implementing the numerical algorithms designed by the authors. The tool was also used to assist in drafting and revising the manuscript, including checking grammar and consistency of notation and identifying relevant literature. The authors directed and reviewed all AI-assisted work and take full responsibility for the correctness of the manuscript.

\renewcommand{\bibfont}{\small}
\setlength{\bibsep}{2pt plus 0.5pt minus 0.5pt}

\end{document}